\documentclass[11pt]{article}
\usepackage[margin=1.3in]{geometry}
\usepackage[T1]{fontenc}
\usepackage{lmodern}
\usepackage{amsmath,amssymb,amsthm,mathtools}
\usepackage{microtype}
\usepackage{enumitem,needspace}
\usepackage[colorlinks=true,allcolors=blue]{hyperref}
\numberwithin{equation}{section}
\newtheorem{theorem}{Theorem}[subsection]
\renewcommand{\thetheorem}{%
  \ifnum\value{subsection}=0 \thesection\else\thesubsection\fi.\arabic{theorem}}
\newtheorem{lemma}[theorem]{Lemma}
\newtheorem{proposition}[theorem]{Proposition}
\newtheorem{corollary}{Corollary}[section]
\theoremstyle{remark}

\newcommand{\HH}{\mathbb H^n}
\setlist[enumerate]{label=\textup{(\arabic*)},leftmargin=*,itemsep=6pt}
\hypersetup{pdftitle={Isolated Singularities of the CR Yamabe Equation on the Heisenberg Group},pdfauthor={Meiqing Xu and Hui Yang}}
\title{\bf Isolated singularities of the CR Yamabe equation on the Heisenberg group}
\author{Meiqing Xu \and Hui Yang}
\date{\today}
\begin{document}
\maketitle
\begin{abstract}
We study isolated singularities of positive solutions to the CR Yamabe
equation
\[
 -\Delta_Hu=u^{(Q+2)/(Q-2)}
 \quad\text{in }B_1\setminus\{0\}\subset\HH,
\]
where $\mathbb H^n=\mathbb C^n\times\mathbb R$ is the $(2n+1)$-dimensional
Heisenberg group ($n\geq1$), $\Delta_H$ is its standard sub-Laplacian,
$Q=2n+2$ is its homogeneous dimension, and $B_1$ is the unit ball with respect to the
Kor\'anyi gauge $\rho(z,t)=(|z|^4+t^2)^{1/4}$. We prove that every positive solution either extends smoothly across
the origin or satisfies $c\rho^{-(Q-2)/2}\leq u\leq C\rho^{-(Q-2)/2}$ near the origin,
and that these bounds hold for global singular solutions on
$\mathbb H^n\setminus\{0\}$. We develop a geometric rigidity argument combining the Pohozaev
flux with an exact analysis of the scaled minima of translated
fundamental solutions on Kor\'anyi spheres.
Through two successive normalizations, we rule out concentration
at scales asymptotically smaller than the distance to the singularity
and establish the upper bound without moving planes,
moving spheres, or a nondegeneracy analysis of the CR bubbles.
We also classify isolated singularities of positive solutions to the
subcritical Lane--Emden equation.



\end{abstract}

\section{Introduction}

In this paper, we study isolated singularities of positive solutions of the CR Yamabe
equation on the Heisenberg group and of its subcritical counterparts.
Let $\HH=\mathbb C^n\times\mathbb R$, $n\geq1$, with group law
\[
 (z,t)\circ(w,s)=(z+w,t+s+2\operatorname{Im}(z\cdot\overline w)).
\]
Writing $z_j=x_j+iy_j$, we use the horizontal vector fields and
sub-Laplacian
\[
 X_j=\partial_{x_j}+2y_j\partial_t,\qquad
 Y_j=\partial_{y_j}-2x_j\partial_t,\qquad
 \Delta_H=\sum_{j=1}^n(X_j^2+Y_j^2).
\]
The homogeneous dimension, dilations, and Kor\'anyi gauge are
\[
 Q=2n+2,\qquad \delta_r(z,t)=(rz,r^2t),\qquad
 \rho(z,t)=(|z|^4+t^2)^{1/4}.
\]
Set $B_r=\{(z, t): \rho(z, t) <r\}$ and
$B_r(a)=\{\xi:\rho(a^{-1}\circ\xi)<r\}$. We consider the CR Yamabe equation
\begin{equation}\label{eq:main}
 -\Delta_Hu=u^p,\quad u>0 \quad\text{in }B_1\setminus\{0\},
\end{equation}
with $p=p_c$, where $p_c$ is the Sobolev critical exponent
\[
p_{\mathrm c}=\frac{Q+2}{Q-2}=1+\frac{2}{n}.
\]
At this exponent,
\eqref{eq:main} has a geometric interpretation. The standard contact
form
\[
 \theta_0=dt+2\sum_{j=1}^n(x_j\,dy_j-y_j\,dx_j)
\]
has vanishing Tanaka--Webster scalar curvature, and prescribing positive
constant Tanaka--Webster scalar curvature for
$\widehat\theta=u^{2/n}\theta_0$ gives the critical equation, after a
constant normalization of $u$. Jerison and Lee \cite{JL1987} developed
the CR Yamabe problem; in \cite{JL1988} they determined the extremals
for the sharp Sobolev inequality on $\HH$ and established the associated
rigidity result. In our normalization the Jerison--Lee bubbles are
\[
 \begin{aligned}
 \mathcal U(z,t)&=\frac{(2n)^n}{\big((1+|z|^2)^2+t^2\big)^{n/2}},\\
 \mathcal U_{\lambda,a}(\xi)&=\lambda^n
 \mathcal U(\delta_\lambda(a^{-1}\circ\xi)),
 \quad \lambda>0,\quad a\in\HH.
 \end{aligned}
\]
The classification of positive entire solutions without auxiliary
integrability or decay assumptions was proved on $\mathbb H^1$ by
Catino, Li, Monticelli, and Roncoroni \cite{CLMR2023}, and for $n\geq2$
by Li \cite{Li2026} and Li--Liu--Ma \cite{LiLiuMa2026}. Each such solution is a
Jerison--Lee bubble. For singular solutions, Afeltra
\cite{Afeltra2020,Afeltra2026} constructed solutions invariant under a
discrete dilation and studied homogeneous solutions and bifurcation;
Case and Takeuchi \cite{CaseTakeuchi2026} obtained related existence
results for complete periodic contact forms. Other relevant developments
include the integral equation of Prajapat and Varghese \cite{PV2025},
the concentration analysis of Palatucci and Piccinini
\cite{PalatucciPiccinini2026}, the CR compactness theorem of Afeltra
\cite{AfeltraCompact}, and the supercritical singular solutions of
Wei and Wu \cite{WeiWu2023}.

In Euclidean space $\mathbb R^N$, $N\geq3$, the corresponding Yamabe equation is $-\Delta u=u^{(N+2)/(N-2)}$. Caffarelli, Gidas, and Spruck \cite{CGS1989} classified its isolated singularities in the punctured unit ball and proved that every positive solution with a nonremovable singularity is asymptotic to a Fowler solution. Korevaar, Mazzeo, Pacard, and Schoen \cite{KMPS1999} gave a different
proof and refined the asymptotics using blow-up analysis, cylinder Jacobi fields, and conformally deformed Fowler
profiles. Han, Li, and Li \cite{HLL2021} obtained asymptotic expansions to arbitrary order. On a Riemannian manifold, the Yamabe equation becomes
\[
 -\Delta_g u+\frac{N-2}{4(N-1)}R_g u
 =c\,u^{(N+2)/(N-2)},\qquad c>0,
\]
where $R_g$ denotes the scalar curvature. For smooth backgrounds not
assumed locally conformally flat, Marques \cite{Marques2008} proved
Fowler asymptotics in dimensions $3\leq N\leq5$, and Xiong and Zhang
\cite{XiongZhang2022} treated dimension $N=6$. Han, Xiong, and Zhang
\cite{HanXiongZhang2023} obtained higher-dimensional results under
suitable flatness assumptions. More recently, Han, Jiang, Wang, Xiong, and Zhang
proved the general classification through dimension $29$ in
\cite{HJWXZ2026I} and constructed counterexamples in every dimension
$N\geq30$ in \cite{HJWXZ2026II}. Isolated singularities of other Yamabe-type equations have also been investigated; see, e.g., \cite{AndradeDoO2024,CJSX2014,Chen-Lin95,Chen-Lin97,Chen-Lin99,HanLiTeixeira2010,JinXiong2021,CongmingLi1996,YYLi2006,Ratzkin2020,TaliaferroZhang} and the references therein.

Throughout this paper, a solution of \eqref{eq:main} means a positive
locally bounded weak solution: $u$ and its horizontal first derivatives
are locally square integrable off zero and
\[
 \int_{B_1}\langle\nabla_Hu,\nabla_H\varphi\rangle\,d\xi
 =\int_{B_1}u^p\varphi\,d\xi
 \qquad  \forall  \varphi\in C_c^\infty(B_1\setminus\{0\}) ,
\]
where $\nabla_H=(X_1,\ldots,X_n,Y_1,\ldots,Y_n)$ and $d\xi$ is
Lebesgue measure, the Haar measure of $\HH$. Harnack's inequality and
interior regularity imply $u\in C^\infty(B_1\setminus\{0\})$.
No condition is imposed on $\partial B_1$. A singularity is removable
if $u$ extends to a positive smooth solution throughout $B_1$.
Our first result classifies isolated singularities of positive solutions
to the critical CR Yamabe equation without symmetry or a priori growth assumption.

\begin{theorem}\label{thm:critical}
Let $n\geq1$ and let $u$ be a positive solution of
\eqref{eq:main} with $p=\frac{Q+2}{Q-2}$. Then exactly one of the following alternatives holds.
\begin{enumerate}
\item The origin is removable.
\item There exist constants $c,C>0$ such that
\begin{equation}\label{eq:critical-twosided}
 c\rho(\xi)^{-(Q-2)/2}\leq u(\xi)
 \leq C\rho(\xi)^{-(Q-2)/2},
 \qquad 0<\rho(\xi)<1/2.
\end{equation}
\end{enumerate}
\end{theorem}

Combining Theorem~\ref{thm:critical} with CR inversion and the classification of bounded positive entire solutions, we obtain the following sharp estimate for global singular solutions.
\begin{corollary}\label{cor:global-critical}
Let $n\geq1$ and let $u$ be a positive solution of
\[
 -\Delta_Hu=u^{(Q+2)/(Q-2)}
 \qquad\text{in }\HH\setminus\{0\}.
\]
If the origin is nonremovable, then there exist constants $c,C>0$ such that
\begin{equation}\label{eq:global-critical-bounds}
 c\rho(\xi)^{-(Q-2)/2}\leq u(\xi)
 \leq C\rho(\xi)^{-(Q-2)/2}
 \qquad\text{for every }\xi\in\HH\setminus\{0\}.
\end{equation}
\end{corollary}

The main issue in Theorem~\ref{thm:critical} is the upper bound:
one must exclude concentration on scales much smaller than the distance
to the origin before annular Harnack estimates become available.
The classical Euclidean proofs use moving planes or moving spheres
\cite{CGS1989,CJSX2014,Chen-Lin95,Chen-Lin97,KMPS1999,CongmingLi1996,YYLi2006,LiZhang2003}. These comparison mechanisms do not
transfer directly to $\HH$: ordinary hyperplane reflections do not
in general preserve $\Delta_H$, and CR inversion does not fix a
Kor\'anyi sphere pointwise. Our proof uses neither method. It also differs from the upper-bound argument
of Han, Jiang, Wang, Xiong, and Zhang \cite{HJWXZ2026I}, which combines
corrected bubble expansions, an adjoint integral identity, and
nondegeneracy estimates. Instead, we adapt the two successive
normalizations in Yang \cite{Yang2026} to the Heisenberg
geometry, using the entire classification, source-mass estimates,
and the Pohozaev flux of sub-Laplacian harmonic limits. More precisely, write
\[
 m(r)=\min_{\rho=r}u,\qquad h(r)=r^nm(r).
\]
An intermediate-scale comparison with an entire bubble yields
\[
 h(r)\,r^n\max_{\rho=r}u\leq C
\]
and a positive lower bound for the mass at each concentration point.
If the upper bound fails at radii $r_j\downarrow0$, the normalization
$u\circ\delta_{r_j}/m(r_j)$ produces a harmonic limit away from finitely
many possible
poles in each compact annulus. The Pohozaev flux and positivity force
this limit to be a single translated fundamental solution. A second
normalization, at a minimum of $h$ between successive scales, produces
another harmonic limit whose spherical minimum, multiplied by the
critical scaling factor, would have a local minimum. Neither a positive
constant nor a translated fundamental solution has this property. The geometric step
specific to $\HH$ is an exact computation of the farthest distance
from a pole to a Kor\'anyi sphere: it gives the strict maximum needed
for the contradiction even when the pole lies on the central axis.
Thus the argument does not require rotational symmetry of a singular
solution or a nondegeneracy theorem for the CR bubble. After the upper
bound, a further minimum-scale argument and a weighted potential
estimate give the removability criterion and hence the lower bound.

We next consider the subcritical Lane--Emden equation with $1<p<p_{\mathrm c}$. Ma and Ou
\cite{MaOu2023} proved the nonexistence of positive entire solutions and the local estimate
\[
 u(\xi)\leq C\rho(\xi)^{-\frac{2}{p-1}}, \qquad 0<\rho(\xi)<1/2.
\]
This estimate controls the rescaled equation on fixed annuli but does
not by itself distinguish removable singularities or determine the
leading term. The relevant threshold is the Serrin exponent
\[
 p_{\mathrm S}=\frac{Q}{Q-2}.
\]
Let $\Gamma=c_Q\rho^{2-Q}$ denote the positive fundamental solution,
normalized by $-\Delta_H\Gamma=\delta_0$. The following theorem
classifies the singularities in the three subcritical ranges.

\begin{theorem}\label{thm:subcritical}
Let $n\geq1$ and let $u$ be a positive solution
of \eqref{eq:main} with $1<p<p_{\mathrm c}$. The following alternatives hold.
\begin{enumerate}
\item If $1<p<p_{\mathrm S}$, then either the origin is removable or
there is a number $a>0$ such that
\begin{equation}\label{eq:weak-asymptotic}
 \lim_{\xi\to0}\frac{u(\xi)}{\Gamma(\xi)}=a.
\end{equation}
In the latter case, $-\Delta_Hu=u^p+a\delta_0$ distributionally
across the origin.

\item If $p=p_{\mathrm S}$, then either the origin is removable or
\begin{equation}\label{eq:log-asymptotic}
 \lim_{\xi\to0}\rho(\xi)^{Q-2}
 \left(\log\frac1{\rho(\xi)}\right)^{(Q-2)/2}u(\xi)=K_n,
\end{equation}
where
\begin{equation}\label{eq:Kn}
 K_n=\left(
  2n^2\frac{\displaystyle\int_0^\pi\sin^n\theta\,d\theta}
               {\displaystyle\int_0^\pi\sin^{n-1}\theta\,d\theta}
 \right)^n.
\end{equation}
In particular $K_1=4/\pi$.

\item If $p_{\mathrm S}<p<p_{\mathrm c}$ and
$\alpha=2/(p-1)$, then either the origin is removable or
there are $c,C>0$ such that
\begin{equation}\label{eq:subcritical-twosided}
 c\rho(\xi)^{-\alpha}\leq u(\xi)\leq C\rho(\xi)^{-\alpha},
 \qquad 0<\rho(\xi)<1/2.
\end{equation}
Moreover, the origin is removable if and only if
\begin{equation}\label{high:liminf}
\liminf_{\xi\to0}\rho(\xi)^\alpha u(\xi)=0.
\end{equation}
\end{enumerate}
\end{theorem}

In Euclidean space $\mathbb R^N$, $N\geq3$, the corresponding
classification results were established by Lions \cite{Lions1980} for $1<p< N/(N-2)$, by Aviles \cite{Aviles1987} for $p=N/(N-2)$, and by Gidas and Spruck \cite{GidasSpruck1981} for $N/(N-2)<p<(N+2)/(N-2)$. On $\HH$, the identity
\[
 -\Delta_H(\rho^{-\alpha})
 =\alpha(Q-2-\alpha)\frac{|z|^2}{\rho^2}\rho^{-\alpha-2}
 \qquad(\rho>0)
\]
shows why the Euclidean radial reduction is unavailable: the angular
factor vanishes on the punctured central axis, so a pure power of
$\rho$ is not a solution of the Lane--Emden equation. For $1<p<p_{\mathrm S}$, we combine the distributional point mass with a
weighted spherical mean and a lower-order potential estimate. For
$p=p_{\mathrm S}$, the essential distinction is between the
$|\nabla_H\rho|^2$-weighted mean associated with $\Delta_H$ and the
unweighted angular integral of $u^p$. A normalization adapted from
\cite[Lemma~3.1]{XuYangSerrin2026} makes the oscillation
relative to the mean vanish; the ratio of the two angular integrals
then determines the exact coefficient $K_n$. For
$p_{\mathrm S}<p<p_{\mathrm c}$, a first-crossing rescaling, as in
\cite[Proposition~3.2]{XuYang2026}, combines the weighted potential
smallness criterion with the Liouville theorem of Ma--Ou \cite{MaOu2023}, turning smallness along a sequence into removability. This establishes the two-sided alternative without assuming cylindrical symmetry or uniqueness of a singular profile.

The paper is organized as follows. Section~\ref{prelim:section}
collects the potential estimates, weighted mean identities, and
removability criterion. Section~\ref{crit:section} proves
Theorem~\ref{thm:critical} and Corollary~\ref{cor:global-critical}.
Section~\ref{subcrit:section} proves
Theorem~\ref{thm:subcritical}, with its three cases treated in
Subsections~\ref{low:section}, \ref{serrin:section}, and
\ref{high:section}, respectively.

\section{Preliminaries}\label{prelim:section}

Throughout the paper, all balls are Kor\'anyi balls. We denote by
$\nabla_E$ and $dS$ the Euclidean gradient and surface measure,
respectively. The letters $c$ and $C$ denote positive constants
that may vary from line to line. We use the fundamental solution of
Folland \cite{Folland1973}, the interior estimates in
\cite{Folland1975,FollandStein1974}, and the Harnack inequalities
and potential theory in \cite{BLU2007,CDG1993}.

For a finite nonnegative measure $\lambda$ on $B_R$, write
\[
 \mathcal N_R\lambda(\xi)
 =\int_{B_R}\Gamma(\eta^{-1}\circ\xi)\,d\lambda(\eta).
\]
When $d\lambda=f\,d\xi$, we write $\mathcal N_R f$ for this potential. We first establish local integrability and the distributional equation
across the origin.

\begin{lemma}\label{crit:extension}
Let $p>1$ and let $u>0$ solve $-\Delta_Hu=u^p$ in
$B_{R_0}\setminus\{0\}$. Then $u$ extends to a nonnegative
superharmonic function in $B_{R_0}$, with
\begin{equation}\label{low:riesz}
 -\Delta_Hu=u^p\,d\xi+a\delta_0
 \quad\text{in }\mathcal D'(B_{R_0}),\qquad
 a\geq0,\qquad u^p\in L^1_{\mathrm{loc}}(B_{R_0}).
\end{equation}
In addition,
\begin{equation}\label{low:initial-integrability}
 u\in L^s_{\mathrm{loc}}(B_{R_0})
 \quad\text{for every }1\leq s<\frac{Q}{Q-2}.
\end{equation}
The coefficient $a$ vanishes whenever $p\geq p_{\mathrm S}$.
\end{lemma}

\begin{proof}
Since $\Gamma$ is positive and harmonic off zero and tends to
infinity at zero, the singleton $\{0\}$ is polar. By the extension
theorem for superharmonic functions and the Riesz representation
theorem \cite[Chapters~9 and~11]{BLU2007}, the extension obtained by
setting
\[
 u(0)=\liminf_{\xi\to0}u(\xi)
\]
is superharmonic and locally integrable in $B_{R_0}$. Its Riesz
measure $\lambda=-\Delta_H u$ is a locally finite nonnegative
Radon measure. For $0<r<R<R_0$, the equation on the punctured ball
gives
\[
 \int_{B_R\setminus\overline B_r} u^p\,d\xi
 =\lambda(B_R\setminus\overline B_r)\leq\lambda(B_R)<\infty.
\]
Letting $r\downarrow0$ shows that $u^p\in L^1(B_R)$. Since
$\lambda$ agrees with $u^p\,d\xi$ off zero, the only remaining
mass is $a=\lambda(\{0\})$. This proves \eqref{low:riesz}.

Fix $0<R<R_0$.
For $1\leq s<Q/(Q-2)$, the triangle inequality and left invariance
of Haar measure give
\[
 \int_{B_R}\Gamma(\eta^{-1}\circ\xi)^s\,d\xi \leq c_Q^s\int_{B_{2R}}\rho(\xi)^{-(Q-2)s}\,d\xi =c_Q^s Q|B_1|\int_0^{2R} t^{Q-1-(Q-2)s}\,dt<\infty
\]
uniformly for $\eta\in B_R$. Here we used $|B_t|=t^Q|B_1|$.
By Minkowski's integral inequality,
\begin{equation}\label{prelim:measure-potential}
 \|\mathcal N_R\lambda\|_{L^s(B_R)}
 \leq \|\Gamma\|_{L^s(B_{2R})}\lambda(B_R).
\end{equation}
This estimate holds for any finite nonnegative measure on $B_R$.
Testing against $\varphi\in C_c^\infty(B_R)$ now gives
\[
 \int_{B_R}\mathcal N_R\lambda\,(-\Delta_H\varphi)\,d\xi =\int_{B_R}\left(\int_{B_R} \Gamma(\eta^{-1}\circ\xi)(-\Delta_H\varphi)(\xi)\,d\xi \right)d\lambda(\eta) =\int_{B_R}\varphi\,d\lambda .
\]
Here Fubini's theorem applies by \eqref{prelim:measure-potential}
with $s=1$. The last equality follows from the defining property of
$\Gamma$ and the left invariance of $\Delta_H$. It follows that
$H_R=u-\mathcal N_R\lambda$ is distributionally harmonic in $B_R$.
By hypoellipticity, $H_R$ agrees almost everywhere with a smooth
harmonic function in $B_R$. Since
$\mathcal N_R\lambda=a\Gamma+\mathcal N_R(u^p)$, we have
\begin{equation}\label{low:local-representation}
 u=a\Gamma+\mathcal N_R(u^p)+H_R
 \qquad\text{a.e. in }B_R.
\end{equation}
Since $R<R_0$ is arbitrary, \eqref{prelim:measure-potential} and the
local boundedness of $H_R$ give \eqref{low:initial-integrability}.

The potential is continuous away from the origin.
On a compact subset of the punctured ball the contribution from
$B_\delta(\xi)$ is bounded uniformly by
$C\int_{B_\delta}\Gamma\,d\eta=O(\delta^2)$, since the density is
locally bounded there. Cutting off this part leaves a continuous
integral by dominated convergence. Thus the representation holds
pointwise off zero.
To bound $H_R$ up to the boundary of $B_R$, take
$R/2\leq\rho(\xi)<R$. For $\eta\in B_{R/4}$ we have
$\rho(\eta^{-1}\circ\xi)\geq R/4$, while on
$B_R\setminus B_{R/4}$ the measure has bounded density $u^p$.
Thus
\[
 \mathcal N_R\lambda(\xi)
 \leq c_Q(R/4)^{2-Q}\lambda(B_{R/4})
 +\sup_{B_R\setminus B_{R/4}}u^p\int_{B_{2R}}\Gamma(\zeta)\,d\zeta .
\]
Since $u$ is bounded on the outer annulus and $H_R$ is smooth
on $\overline B_{R/2}$, we obtain $H_R\in L^\infty(B_R)$.

Finally, suppose $a>0$. By \eqref{low:local-representation} and
the nonnegativity of $\mathcal N_R(u^p)$,
\[
 u(\xi)\geq a\Gamma(\xi)-\|H_R\|_{L^\infty(B_R)}
 \geq \tfrac a2\Gamma(\xi)
\]
for all sufficiently small $\rho(\xi)>0$. If $p\geq p_{\mathrm S}$,
then $(Q-2)p\geq Q$, and for small $r>0$ this would give
\[
 \int_{B_r}u^p\,d\xi\geq c\int_0^r s^{Q-1-(Q-2)p}\,ds=\infty .
\]
This contradicts \eqref{low:riesz} and proves that $a=0$.
\end{proof}

In particular, if $u$ is bounded near zero, then $a=0$ by the
same lower bound. In this case $-\Delta_Hu=u^p$ holds across zero
with a locally bounded right-hand side. Interior regularity gives
a continuous extension, and the strong maximum principle gives
$u(0)>0$. Since $s\mapsto s^p$ is smooth for $s>0$, repeated
interior estimates yield a smooth extension.

The next lemma bounds the mass of the normalized solutions in
Section~\ref{crit:section} before a pointwise upper bound is available.

\begin{lemma}\label{crit:integral-estimate}
Let $p>1$ and suppose $v\geq0$ is superharmonic in $B_{8r}(z)$ with Riesz measure
$-\Delta_Hv=\varepsilon v^p\,d\xi$, where $\varepsilon>0$.
Then
\begin{equation}\label{crit:local-integral}
 \varepsilon\int_{B_r(z)}v^p\,d\xi
 \leq Cr^{Q-2}\inf_{B_{2r}(z)}v ,
\end{equation}
where $C$ depends only on $n$.
\end{lemma}

\begin{proof}
Fix $x\in B_{2r}(z)$. We have
$B_r(z)\subset B_{3r}(x)$ and
$\overline{B_{5r}(x)}\subset B_{8r}(z)$.
We may assume $v(x)<\infty$. Apply the Poisson--Jensen formula
\cite[Corollary~1.3, (1-11)]{BLT2014} to $-v$ on $B_{5r}(x)$.
The boundary average of $v$ is nonnegative, and the kernel in the
integral is nonnegative on $B_{5r}(x)$. Discarding the boundary term
and restricting the integral to $B_r(z)$ gives
\[
 v(x)\geq \varepsilon\int_{B_r(z)}
 \bigl(\Gamma(x^{-1}\circ y)-c_Q(5r)^{2-Q}\bigr)v(y)^p\,dy.
\]
For $y\in B_r(z)$ we have $\rho(x^{-1}\circ y)<3r$. Hence
\[
 v(x)\geq c_Q(3^{2-Q}-5^{2-Q})r^{2-Q}
 \varepsilon\int_{B_r(z)}v(y)^p\,dy .
\]
Taking the infimum over $x\in B_{2r}(z)$ proves
\eqref{crit:local-integral}.
\end{proof}

We next introduce the weighted spherical mean used below and at the
Serrin exponent.
For $\gamma=Q-2=2n$ and $\Sigma=\partial B_1$, let $d\mu$ be the
polar measure on $\Sigma$, so that
\begin{equation}\label{low:polar}
 \int_{\HH}f(\xi)\,d\xi
 =\int_0^\infty r^{Q-1}\int_\Sigma f(\delta_r\omega)\,d\mu(\omega)\,dr.
\end{equation}
By coarea, $d\mu=dS/|\nabla_E\rho|$ on $\Sigma$, and
\begin{equation}\label{prelim:coarea}
 \int_{\partial B_r}\frac{f}{|\nabla_E\rho|}\,dS
 =r^{Q-1}\int_\Sigma f(\delta_r\omega)\,d\mu(\omega).
\end{equation}
Since $|\nabla_H\rho(z,t)|^2=|z|^2/\rho^2$, the weight in the
spherical mean associated with $\Delta_H$ is not constant. Put
\begin{equation}\label{low:angular-constants}
 \psi=|\nabla_H\rho|^2\big|_\Sigma=|z|^2\big|_\Sigma,\qquad
 \sigma=\int_\Sigma d\mu,\qquad
 \kappa=\int_\Sigma\psi\,d\mu .
\end{equation}
Here $0<\kappa\leq\sigma<\infty$ since $|\nabla_E\rho|$ does not
vanish on $\Sigma$ and $0\leq\psi\leq1$ with $\psi>0$ away from
the two points of $\Sigma$ on the central axis. For a solution
of \eqref{eq:main}, define
\begin{equation}\label{low:mean-integral}
 M(r)=\frac1\kappa\int_\Sigma\psi(\omega)u(\delta_r\omega)\,d\mu(\omega),
 \qquad F(r)=\int_{B_r}u^p\,d\xi.
\end{equation}

\Needspace{10\baselineskip}
The derivative formula of Bonfiglioli, Lanconelli, and Tommasoli
\cite[Theorem~1.2]{BLT2014} gives the following identities.

\begin{lemma}\label{low:mean-estimates}
With the normalizations in \eqref{low:riesz} and
\eqref{low:angular-constants}, one has
\begin{align}
 -\kappa r^{Q-1}M'(r)&=a+F(r)\qquad (0<r<1),
 \label{low:mean-flux}\\
 \lim_{r\downarrow0}r^\gamma M(r)&=\frac{a}{\gamma\kappa}.
 \label{low:mean-leading}
\end{align}
\end{lemma}

\begin{proof}
The radius parameter in \cite{BLT2014} is
$\tau=r^\gamma/c_Q$, for which $\{\Gamma>1/\tau\}=B_r$.
On $\partial B_r$ the chain rule gives
\[
 \frac{|\nabla_H\Gamma|^2}{|\nabla_E\Gamma|}
 =\gamma c_Q r^{-\gamma-1}
  \frac{|\nabla_H\rho|^2}{|\nabla_E\rho|}.
\]
Since $\gamma+1=Q-1$ and $|\nabla_H\rho|^2$ is homogeneous of degree
zero, the spherical average of $f$ in \cite[(1-2)--(1-3)]{BLT2014}
becomes, by \eqref{prelim:coarea},
\[
 \int_{\partial B_r} f\frac{|\nabla_H\Gamma|^2}{|\nabla_E\Gamma|}\,dS
 =\gamma c_Q\int_\Sigma \psi(\omega)f(\delta_r\omega)\,d\mu(\omega).
\]
Taking $f=1$ and using the normalization of the spherical average,
we obtain $\gamma c_Q\kappa=1$. Therefore,
\begin{equation}\label{low:fundamental-normalization}
 \Gamma(\xi)=\frac{\rho(\xi)^{-\gamma}}{\gamma\kappa}.
\end{equation}
Taking $f=-u$, we obtain the spherical average $-M(r)$, and the
corresponding Riesz measure has total measure $a+F(r)$ in $B_r$.
Hence \cite[(1-8)]{BLT2014} yields
\[
 -M'(r)=\frac{\tau'(r)}{\tau(r)^2}\bigl(a+F(r)\bigr)
        =\frac{a+F(r)}{\kappa r^{Q-1}}
\]
for almost every $r$. Since $u$ is smooth off zero, $M'$ is
continuous on $(0,1)$, and $F$ is continuous by \eqref{low:riesz}.
Thus \eqref{low:mean-flux} holds for every $r\in(0,1)$.
Integrating between $r$ and a fixed $R\in(r,1)$, we obtain
\[
 M(r)=M(R)+\frac{a}{\gamma\kappa}
  (r^{-\gamma}-R^{-\gamma})
  +\frac1\kappa\int_r^R F(s)s^{-\gamma-1}\,ds .
\]
To estimate the last term, let $\varepsilon>0$ and take
$0<\delta<R$ such that $F(\delta)<\varepsilon$. This is possible
by the local integrability of $u^p$. For $0<r<\delta$,
\[
 0\leq r^\gamma\int_r^R F(s)s^{-\gamma-1}\,ds
 \leq \frac{\varepsilon}{\gamma}
      +r^\gamma F(R)\int_\delta^R s^{-\gamma-1}\,ds .
\]
Letting first $r\downarrow0$ and then $\varepsilon\downarrow0$
gives \eqref{low:mean-leading}.
\end{proof}

We use two potential estimates to improve growth bounds through
\eqref{low:local-representation}.
For $2<\beta<Q$, Folland's convolution theorem
\cite[Proposition~1.13]{Folland1975} gives
\begin{equation}\label{low:power-potential}
 \int_{\HH}\Gamma(\eta^{-1}\circ\xi)\rho(\eta)^{-\beta}\,d\eta
 \leq C_\beta\rho(\xi)^{2-\beta}\qquad(\xi\ne0).
\end{equation}
Indeed, $\rho^{-\beta}$ and $\Gamma$ are kernels of types $Q-\beta$
and $2$, respectively. Their types are positive and add up to less
than $Q$. Thus their convolution is smooth off zero and homogeneous
of degree $2-\beta$. The bound on the unit sphere gives
\eqref{low:power-potential} with a constant independent of the
radius of any truncation.

If $s>Q/2$ and $s'=s/(s-1)$, then $s'<Q/(Q-2)$, and H\"older's
inequality gives
\begin{equation}\label{prelim:boundedpotential}
 \|\mathcal N_R f\|_{L^\infty(B_R)}
 \leq \|\Gamma\|_{L^{s'}(B_{2R})}\|f\|_{L^s(B_R)} .
\end{equation}
In particular, this potential is bounded when
$|f|\leq C\rho^{-\beta}$ with $0<\beta<2$, by choosing
$Q/2<s<Q/\beta$.

\Needspace{10\baselineskip}
For $p>p_{\mathrm S}$ the next lemma gives removability when
$\rho^{2/(p-1)}u$ is uniformly small near zero. In the Euclidean
case, the proof of \cite[Lemma~3.1]{XuYang2026} uses sums of radial
powers as comparison functions. Since the sub-Laplacian of a power
of $\rho$ vanishes on the punctured central axis, we use
\eqref{low:power-potential} to improve the growth bound for $u$.

\begin{lemma}\label{high:smallness}
Let $p>p_{\mathrm S}$ and $\alpha=2/(p-1)$. There exists
$\varepsilon_*=\varepsilon_*(n,p)>0$ such that every positive
solution of $-\Delta_Hu=u^p$ in $B_{R_0}\setminus\{0\}$ satisfying
\begin{equation}\label{high:small-bound}
 u(\xi)\leq\varepsilon_*\rho(\xi)^{-\alpha}
 \qquad(0<\rho(\xi)<R_0)
\end{equation}
extends smoothly across zero.
\end{lemma}

\begin{proof}
Fix $0<R<R_0$. Since $p>p_{\mathrm S}$, Lemma~\ref{crit:extension}
gives $a=0$. By \eqref{low:local-representation}, we have
\begin{equation}\label{prelim:resolvent}
 u=H_R+Tu,\qquad
 Tf(\xi)=\int_{B_R}\Gamma(\eta^{-1}\circ\xi)
 u(\eta)^{p-1}f(\eta)\,d\eta
\end{equation}
on $B_R\setminus\{0\}$, with $H_R$ bounded. We solve this equation
with growth $O(\rho^{-\beta})$, where $\beta<\alpha$ and $p\beta<2$,
then use uniqueness in the class $O(\rho^{-\alpha})$ to identify
that solution with $u$.

For $0<\lambda<Q-2$, let $X_\lambda$ be the Banach space of
Borel functions on this punctured ball with finite norm
\[
 \|f\|_{X_\lambda}=\sup_{0<\rho(\xi)<R}\rho(\xi)^\lambda|f(\xi)|.
\]
The identity $\alpha(p-1)=2$ gives
$u^{p-1}\leq\varepsilon_*^{p-1}\rho^{-2}$. Since
$2<\lambda+2<Q$, \eqref{low:power-potential} yields
\[
 |Tf(\xi)|\leq\varepsilon_*^{p-1}\|f\|_{X_\lambda} \int_{B_R}\Gamma(\eta^{-1}\circ\xi)\rho(\eta)^{-\lambda-2}\,d\eta \leq C_{\lambda+2}\varepsilon_*^{p-1} \|f\|_{X_\lambda}\rho(\xi)^{-\lambda}.
\]
Thus
\begin{equation}\label{prelim:op-norm}
 \|T\|_{X_\lambda\to X_\lambda}
 \leq C_{\lambda+2}\varepsilon_*^{p-1}
 \qquad(0<\lambda<Q-2),
\end{equation}
where $C_{\lambda+2}$ is independent of $R$ and $u$.

Choose $\beta=\frac12\min\{\alpha,2/p\}$, so that
$0<\beta<\alpha<Q-2$ and $p\beta<2$. Take $\varepsilon_*>0$ with
\[
 \max\{C_{\alpha+2},C_{\beta+2}\}\varepsilon_*^{p-1}\leq\tfrac12 .
\]
Then $I-T$ is invertible on both $X_\alpha$ and $X_\beta$.
We have $u\in X_\alpha$ by \eqref{high:small-bound}.
Since $H_R$ is bounded, $H_R\in X_\beta$, and the Neumann series
\[
 v=\sum_{k=0}^\infty T^k H_R
\]
converges in $X_\beta$ by \eqref{prelim:op-norm}. It satisfies
$(I-T)v=H_R$. The inclusion $X_\beta\subset X_\alpha$ is continuous,
because
\[
 \|f\|_{X_\alpha}
 \leq R^{\alpha-\beta}\|f\|_{X_\beta}.
\]
Consequently $v$ and $u$ solve the same equation in $X_\alpha$.
In that space,
\[
 \|u-v\|_{X_\alpha}=\|T(u-v)\|_{X_\alpha}
 \leq\tfrac12\|u-v\|_{X_\alpha}.
\]
This proves $u=v\in X_\beta$.

We now have $u^p\leq C\rho^{-p\beta}$. Since $p\beta<2$, choose
$Q/2<s<Q/(p\beta)$. Then
\[
 \int_{B_R}u^{ps}\,d\xi
 \leq C\int_0^R r^{Q-1-p\beta s}\,dr<\infty .
\]
It follows from \eqref{prelim:boundedpotential} that
$Tu=\mathcal N_R(u^p)$ is bounded. Hence $u=H_R+Tu$ is bounded
near zero, and the observation following Lemma~\ref{crit:extension}
gives removability.
\end{proof}

For Section~\ref{crit:section} and Subsection~\ref{high:section}, we record the
annular Harnack comparison that transfers smallness from points to spheres.
Whenever a solution of \eqref{eq:main} satisfies
$u\leq C\rho^{-\alpha}$ near zero with $\alpha=2/(p-1)$, set
\[
 m(r)=\min_{\rho=r}u,\qquad v_r=r^\alpha u\circ\delta_r.
\]
The homogeneity of $\Delta_H$ and the identity $\alpha p=\alpha+2$
give
\[
 -\Delta_H v_r(\xi)=r^{\alpha+2}u(\delta_r\xi)^p=v_r(\xi)^p
 \quad\text{in }B_{1/r}\setminus\{0\}.
\]
On each fixed compact annulus the linear potential is bounded:
\[
 -\Delta_Hv_r=a_r v_r,\qquad
 a_r(\xi)=r^2u(\delta_r\xi)^{p-1}
 \leq C r^2(r\rho(\xi))^{-2}=C\rho(\xi)^{-2}.
\]
For a compact set $K\subset\HH\setminus\{0\}$, choose
$0<b<1<B$ such that $K\cup\Sigma\subset\{b<\rho<B\}$.
For small $r$, the bound for $a_r$ holds on $\{b/2<\rho<2B\}$.
A finite chain of balls in this larger annulus and Harnack's
inequality \cite{CDG1993} give
\[
 \sup_{K\cup\Sigma}v_r\leq C_K\inf_{K\cup\Sigma}v_r.
\]
Since $\min_\Sigma v_r=r^\alpha m(r)$, division by $r^\alpha$
yields
\begin{equation}\label{prelim:annular}
 c_K m(r)\leq u(\delta_r\xi)\leq C_K m(r)
 \qquad(\xi\in K)
\end{equation}
with constants independent of $r$. In particular the same estimate
holds with $M(r)$ in place of $m(r)$, since
$m(r)\leq M(r)\leq\max_{\rho=r}u$.

For $1<p<p_{\mathrm c}$ the growth bound follows from
Ma--Ou \cite[Theorem~1.2]{MaOu2023}. To compare normalizations,
their fields $Z_j=(X_j-iY_j)/2$ satisfy
\[
 \sum_{j=1}^n(Z_j\overline Z_j+\overline Z_jZ_j)
 =\tfrac12\Delta_H .
\]
Thus $v=(4n^2)^{-1/(p-1)}u$ solves their equation
$-\tfrac12\Delta_Hv=2n^2v^p$. The same change of amplitude applies
to their entire-space theorem.
At $p=p_{\mathrm c}$ we will use \eqref{prelim:annular} only after
proving the growth bound in Proposition~\ref{crit:upper}.

\Needspace{10\baselineskip}
The Pohozaev flux in Section~\ref{crit:section} contains $\partial_t v$,
so the compactness result below includes ordinary first derivatives.

\begin{lemma}\label{prelim:compactness}
Let $p>1$ and let $v_j\geq0$ be locally uniformly bounded weak
solutions of
\[
 -\Delta_Hv_j=\varepsilon_j v_j^p
 \quad\text{in an open set }\Omega\subset\HH,\qquad
 0\leq\varepsilon_j\leq E<\infty.
\]
Then $\{v_j\}$ is precompact in ordinary Euclidean
$C^1_{\mathrm{loc}}(\Omega)$. If $\inf_j\inf_K v_j>0$ for each
nonempty $K\Subset\Omega$, the family is precompact in
$C^\infty_{\mathrm{loc}}(\Omega)$.
\end{lemma}

\begin{proof}
Fix $K\Subset\Omega$. On a neighborhood of $K$ with compact closure
in $\Omega$, the local upper bounds give a common bound for
$f_j=\varepsilon_jv_j^p$. Interior H\"older estimates first give
uniform local H\"older bounds for $v_j$. If $0\leq v_j\leq M$
on this neighborhood, then
\[
 |f_j(\xi)-f_j(\eta)|
 \leq E pM^{p-1}|v_j(\xi)-v_j(\eta)|.
\]
Thus the right-hand sides satisfy uniform H\"older estimates as well.
The subelliptic Schauder estimates
\cite{Folland1975,FollandStein1974} give a uniform bound for
$\|v_j\|_{C_H^{2,\theta}(K)}$ for some $0<\theta<1$. In particular,
all horizontal derivatives of order at most two are uniformly
bounded and equicontinuous on $K$.
For each $1\leq\ell\leq n$ we have
\[
 \partial_t v_j=-\tfrac14(X_\ell Y_\ell-Y_\ell X_\ell)v_j,
 \quad
 \partial_{x_\ell}v_j=X_\ell v_j-2y_\ell\partial_t v_j,
 \quad
 \partial_{y_\ell}v_j=Y_\ell v_j+2x_\ell\partial_t v_j.
\]
The coefficients in these identities are smooth, and the group
distance induces the Euclidean topology. Hence the ordinary first
derivatives of $v_j$ are uniformly bounded and equicontinuous on
$K$. The Arzel\`a--Ascoli theorem and a diagonal argument give the
first assertion.

If the additional lower bound holds, the values of $v_j$ on each
compact subset lie in a fixed compact interval of $(0,\infty)$.
All derivatives of $s\mapsto s^p$ are bounded on that interval.
Repeated interior estimates therefore give uniform local bounds for
horizontal derivatives of every order. By the same commutator
identities, an ordinary derivative of order $k$ can be expressed
using horizontal derivatives of order at most $2k$ with smooth
coefficients. Another diagonal argument gives precompactness in
$C^\infty_{\mathrm{loc}}(\Omega)$.
\end{proof}

\section{The critical case}\label{crit:section}

Throughout this section,
\[
 Q=2n+2,\qquad q=p_{\mathrm c}=\frac{Q+2}{Q-2}=1+\frac2n,
 \qquad \Gamma=c_Q\rho^{-2n}.
\]
We compute the Pohozaev flux at a harmonic pole and compare rescaled
solutions with the entire bubble on expanding balls. Inspired by \cite[Section~2]{Yang2026}, two successive normalizations by the spherical
minimum then yield harmonic limits classified by the flux.

\subsection{Pohozaev flux and bubble estimates}

Both normalizations lead to equations of the form
\begin{equation}\label{crit:scaled-equation}
 -\Delta_Hv=\varepsilon v^q,\qquad \varepsilon\geq0.
\end{equation}
Let $Z$ generate the dilations and let $A_v$ be the horizontal
gradient viewed as a Euclidean vector field:
\[
 Z=\sum_{j=1}^n(x_j\partial_{x_j}+y_j\partial_{y_j})+2t\partial_t,
 \qquad A_v=\sum_{j=1}^n\big((X_jv)X_j+(Y_jv)Y_j\big).
\]
For the Euclidean outward normal $\nu$ and surface measure $dS$, set
\begin{align}
 J_\varepsilon(v)
   &=(Zv+nv)A_v+
    \left(\frac{\varepsilon v^{q+1}}{q+1}
               -\frac{|\nabla_Hv|^2}{2}\right)Z,\label{crit:J}\\
 P_\varepsilon(v,r)
   &=\int_{\partial B_r}J_\varepsilon(v)\cdot\nu\,dS,\qquad
 P_\varepsilon(v,r;z)=P_\varepsilon(v_z,r),\label{crit:P}
\end{align}
where $v_z(\xi)=v(z\circ\xi)$. Left invariance transfers
\eqref{crit:scaled-equation} from $B_R(z)$ to $B_R$, so the second
formula in \eqref{crit:P} defines the flux centered at $z$.
For $\varepsilon=0$ we omit the
nonlinear term and allow harmonic functions of either sign.
Since $Zv$ involves the central derivative, we use the ordinary
$C^1$ convergence in Lemma~\ref{prelim:compactness} when passing
to the limit in \eqref{crit:P}.
We denote the radius-independent flux in the next lemma by
$P_\varepsilon(v)$.

\begin{lemma}\label{crit:flux}
If $v$ solves \eqref{crit:scaled-equation} in
$B_{R_2}\setminus\overline B_{R_1}$, then $P_\varepsilon(v,r)$
is constant for $R_1<r<R_2$. If $v$ solves the equation in
$B_R$, then $P_\varepsilon(v,r)=0$ for $0<r<R$.
\end{lemma}

\begin{proof}
We apply the Pohozaev identity \cite[Proposition~3.2]{AfeltraCompact}
on $B_{r_2}\setminus\overline B_{r_1}$ or on $B_r$.
In the real frame used in \cite[Section~3]{AfeltraCompact},
$\Delta_b=\Delta_H/4$. Hence the nonlinearity and its primitive are
\[
 f(s)=\frac{\varepsilon}{4}(s_+)^q,\qquad
 F(s)=\frac{\varepsilon}{4(q+1)}(s_+)^{q+1}.
\]
Since $f$ is independent of the point in $\HH$, the volume
integrand in that identity reduces to
\[
 QF(v)-nvf(v)=\frac{\varepsilon}{4}
 \left(\frac{Q}{q+1}-n\right)(v_+)^{q+1}=0 .
\]
In the same frame the horizontal gradient as a vector field is
$A_v/4$ and its squared length is $|\nabla_Hv|^2/4$ in our notation.
Thus the boundary integrand is the normal component of
$J_\varepsilon(v)/4$ for the metric used there.
The flux of a vector field is the integral of its
contraction with the volume form. The two volume forms differ by a
constant, so the vanishing boundary integral gives
\[
 P_\varepsilon(v,r_2)-P_\varepsilon(v,r_1)=0
 \qquad(R_1<r_1<r_2<R_2)
\]
on the annulus and $P_\varepsilon(v,r)=0$ on a full ball.
\end{proof}

For the flux scaling, on $\partial B_r$ we have
$\nu=\nabla_E\rho/|\nabla_E\rho|$ and $Z\rho=r$. Hence
\[
 J_\varepsilon(v)\cdot\nu=\frac{1}{|\nabla_E\rho|}
 \left[(Zv+nv)\langle\nabla_Hv,\nabla_H\rho\rangle+
 r\left(\frac{\varepsilon v^{q+1}}{q+1}
 -\frac{|\nabla_Hv|^2}{2}\right)\right].
\]
Put $v_r=v\circ\delta_r$. The identities
\[
 Zv_r=(Zv)\circ\delta_r,\qquad
 \nabla_H v_r=r(\nabla_Hv)\circ\delta_r,\qquad
 (\nabla_H\rho)\circ\delta_r=\nabla_H\rho
\]
and the surface measure scaling \eqref{prelim:coarea} give
\[
 P_\varepsilon(v,r)=r^{Q-2}\int_\Sigma\bigg[ (Zv_r+nv_r)\langle\nabla_Hv_r,\nabla_H\rho\rangle +\frac{\varepsilon r^2 v_r^{q+1}}{q+1} -\frac{|\nabla_Hv_r|^2}{2}\bigg]\,d\mu .
\]
Equivalently,
\begin{equation}\label{eq:crit:dilation-flux}
 P_\varepsilon(v,r)=r^{Q-2}P_{\varepsilon r^2}(v\circ\delta_r,1).
\end{equation}
We compute the pole flux with $-\Delta_H\Gamma=\delta_0$;
compare \cite[Proposition~3.4]{AfeltraCompact}, which uses a different
normalization.

\begin{lemma}\label{crit:pole-flux-lemma}
Let $W=a\Gamma+g$ in $B_{r_0}\setminus\{0\}$, where $a>0$ and $g$
is smooth and harmonic throughout $B_{r_0}$. Then
\begin{equation}\label{crit:poleflux}
 P_0(W,r)=-na g(0)\qquad(0<r<r_0).
\end{equation}
\end{lemma}

\begin{proof}
By homogeneity and \eqref{eq:crit:dilation-flux},
\[
 P_0(\Gamma,r)=r^{2n}P_0(r^{-2n}\Gamma,1)
 =r^{-2n}P_0(\Gamma,1).
\]
The left side is independent of $r$ by Lemma~\ref{crit:flux}.
It follows that $P_0(\Gamma,1)=0$.

To compute the contribution from $g$, set
\[
 W_r(\xi)=r^{2n}W(\delta_r\xi)
         =a\Gamma(\xi)+r^{2n}g(\delta_r\xi).
\]
On a fixed neighborhood of $\partial B_1$, smoothness of $g$ gives
\[
 g\circ\delta_r=g(0)+O(r),\qquad
 \nabla_E(g\circ\delta_r)=O(r),
\]
since the horizontal coordinates are multiplied by $r$ and the
central coordinate by $r^2$. Thus
\[
 W_r=a\Gamma+r^{2n}g(0)+O(r^{2n+1})\quad\text{in }C^1.
\]
By \eqref{crit:J}, for any constant $b$ we have
\[
 J_0(a\Gamma+b)=a^2J_0(\Gamma)+nabA_\Gamma.
\]
As $J_0$ is quadratic in the function and its first derivatives,
the $C^1$ remainder contributes $O(r^{2n+1})$ to the flux on
$\partial B_1$. Taking $b=r^{2n}g(0)$, we obtain
\[
 P_0(W_r,1) =a^2P_0(\Gamma,1) +na r^{2n}g(0)\int_{\partial B_1}A_\Gamma\cdot\nu\,dS +O(r^{2n+1}) =-na r^{2n}g(0)+O(r^{2n+1}),
\]
where the integral equals $-1$ by the normalization of $\Gamma$.
Using \eqref{eq:crit:dilation-flux} and $Q-2=2n$ yields
\[
 P_0(W,r)=r^{2n}P_0(W\circ\delta_r,1)
 =r^{-2n}P_0(W_r,1)=-na g(0)+O(r).
\]
Let $r\downarrow0$ and use Lemma~\ref{crit:flux} once more.
\end{proof}

For a nonnegative superharmonic function on the whole group,
zero flux at a pole forces the following rigidity.

\begin{lemma}\label{crit:single-pole-rigidity}
Let $W\geq0$ be superharmonic on $\HH$ and harmonic in
$B_{r_0}(z)\setminus\{z\}$, with a nonremovable singularity at $z$.
If $P_0(W,r;z)=0$ for some $0<r<r_0$, then for some $a>0$,
\begin{equation}\label{crit:singlepole}
 W(\xi)=a\Gamma(z^{-1}\circ\xi)\qquad(\xi\neq z).
\end{equation}
\end{lemma}

\begin{proof}
Translate $z$ to the origin. By B\^ocher's theorem
\cite[Theorem~1.9]{BLT2014}, we have
\[
 W=a\Gamma+g\quad\text{in }B_{r_0}\setminus\{0\},
 \qquad -\Delta_Hg=0\quad\text{in }B_{r_0}.
\]
The coefficient $a$ is nonnegative, and $a=0$ would give a harmonic
extension at the origin. Hence $a>0$. Applying $-\Delta_H$ in
distributions on $B_{r_0}$ shows that the Riesz measure
$\lambda=-\Delta_HW$ satisfies $\lambda|_{B_{r_0}}=a\delta_0$.

We show that $W-a\Gamma\geq0$ on the whole group.
For $\xi\neq0$ and $R>\rho(\xi)$, the Poisson--Jensen
formula \cite[Corollary~1.3]{BLT2014} applied to $-W$ on
$B_R(\xi)$ gives
\[
 W(\xi) \geq\int_{B_R(\xi)} \big(\Gamma(\xi^{-1}\circ\eta)-c_QR^{-2n}\big)\,d\lambda(\eta) \geq a\big(\Gamma(\xi)-c_QR^{-2n}\big).
\]
In the last inequality we retained only the contribution of
$a\delta_0$ to the integral, using $\Gamma(\xi^{-1})=\Gamma(\xi)$
and the nonnegativity of the kernel on $B_R(\xi)$. Letting $R\to\infty$ yields
\[
 W(\xi)\geq a\Gamma(\xi)\qquad(\xi\neq0).
\]
Define
\[
 V(\xi)=
 \begin{cases}
 W(\xi)-a\Gamma(\xi),&\xi\neq0,\\
 g(0),&\xi=0.
 \end{cases}
\]
Then $V$ is superharmonic away from zero and agrees with $g$
throughout $B_{r_0}$. By continuity at zero, $V\geq0$ on the
whole group. Lemma~\ref{crit:pole-flux-lemma} gives
\[
 0=P_0(W,r)=-na g(0)=-naV(0).
\]
Since $a>0$, $V$ attains its minimum at zero. The strong
maximum principle gives $V\equiv0$. Translating back proves
\eqref{crit:singlepole}.
\end{proof}

The entire classification \cite{CLMR2023,Li2026,LiLiuMa2026}
identifies every bounded positive entire solution of
$-\Delta_Hv=v^q$ as a left translate and critical dilation of a
Jerison--Lee bubble. To fix the scale for our equation, recall that
\[
 U(z,t)=\big((1+|z|^2)^2+t^2\big)^{-n/2}
 \qquad\text{satisfies}\qquad -\Delta_H U=4n^2 U^q .
\]
Since $U$ attains its unique maximum at zero, a solution centered
there has the form $v=A\,U\circ\delta_\lambda$ with $A,\lambda>0$.
By homogeneity,
\[
 -\Delta_Hv=4n^2A\lambda^2 U^q\circ\delta_\lambda
           =4n^2\lambda^2 A^{1-q}v^q.
\]
It follows that $A^{q-1}=4n^2\lambda^2$, or $A=(2n\lambda)^n$.
The normalization $v(0)=\sup_{\HH}v=1$ fixes $\lambda=1/(2n)$.
Thus the only possible entire limit with this normalization is
\[
 \mathcal B(z,t)
 =\left(1+\frac{|z|^2}{2n^2}+\frac{\rho(z,t)^4}{16n^4}\right)^{-n/2}.
\]
Put $b_n=(4n^2)^n/c_Q$. We shall use
\begin{equation}\label{crit:bubbletail}
 \mathcal B\leq b_n\Gamma,\qquad
 R^{2n}\mathcal B\circ\delta_R\longrightarrow b_n\Gamma,\qquad
 \int_{\HH}\mathcal B^q\,d\xi=b_n .
\end{equation}
For the first two assertions, write
\[
 U_R(z,t):=R^{2n}\mathcal B(\delta_R(z,t))
 =\left(R^{-4}+\frac{|z|^2}{2n^2R^2}
 +\frac{\rho(z,t)^4}{16n^4}\right)^{-n/2}.
\]
Dropping the first two terms inside the parentheses gives the upper
bound, and the convergence as $R\to\infty$ holds in
$C^\infty_{\mathrm{loc}}(\HH\setminus\{0\})$. In particular the
leading term is constant on $\partial B_1$ even though $\mathcal B$
varies along this sphere.

To evaluate the mass, observe that
\[
 -\Delta_H U_R=R^{2n+2}(-\Delta_H\mathcal B)\circ\delta_R
              =R^Q\mathcal B^q\circ\delta_R.
\]
Since $\operatorname{div}A_{U_R}=\Delta_H U_R$, a change of
variables and the divergence theorem give
\[
 \int_{B_R}\mathcal B^q\,d\xi =\int_{B_1}R^Q\mathcal B^q(\delta_R\xi)\,d\xi =-\int_{\partial B_1}A_{U_R}\cdot\nu\,dS \longrightarrow -b_n\int_{\partial B_1}A_\Gamma\cdot\nu\,dS=b_n .
\]

The following concentration estimate will control contact points with a multiple of $\mathcal B$ and
locate poles of the normalized limit.

\begin{lemma}\label{crit:concentration}
Let $v>0$ solve \eqref{crit:scaled-equation} in $\Omega$ with
$\varepsilon>0$, and put $\Theta=\varepsilon^{1/2}v^{1/n}$.
Suppose $B_{2/\Theta(z)}(z)\subset\Omega$ and
\begin{equation}\label{crit:doubling}
 \Theta\leq2\Theta(z)\quad\text{in }B_{2/\Theta(z)}(z).
\end{equation}
There are constants $c_0\in(0,1)$ and $c_1>0$, depending only
on $n$, such that
\begin{equation}\label{crit:core}
 \varepsilon\int_{B_{c_0/\Theta(z)}(z)}v^q\,d\xi
 \geq\frac{c_1}{\varepsilon^nv(z)}.
\end{equation}
\end{lemma}

\begin{proof}
Define
\[
W(\xi):=\frac{v(z\circ\delta_{1/\Theta(z)}\xi)}{v(z)},
\qquad \xi\in B_2.
\]
Left invariance and homogeneity give
\[
-\Delta_HW
=\frac{\varepsilon v(z)^{q-1}}{\Theta(z)^2}W^q
=W^q
\quad\text{in }B_2.
\]
Moreover, \eqref{crit:doubling} implies that
\[
0<W\leq 2^n
\quad\text{in }B_2,
\qquad W(0)=1.
\]
By interior H\"older estimates, there exists
$c_0\in(0,1)$, depending only on $n$, such that
\[
W\geq\frac12
\quad\text{in }B_{c_0}.
\]
Consequently,
\[
v\geq\frac{v(z)}2
\quad\text{in }B_{c_0/\Theta(z)}(z).
\]
It follows that
\[
\begin{aligned}
\varepsilon\int_{B_{c_0/\Theta(z)}(z)}v^q\,d\xi
&\geq\varepsilon\left(\frac{v(z)}2\right)^q
|B_{c_0/\Theta(z)}(z)|\\
&=c_1\varepsilon v(z)^q\Theta(z)^{-Q} =c_1\varepsilon^{1-Q/2}v(z)^{q-Q/n} =\frac{c_1}{\varepsilon^nv(z)},
\end{aligned}
\]
where $c_1=2^{-q}c_0^Q|B_1|$ and we used
$1-Q/2=-n$ and $q-Q/n=-1$.
\end{proof}

For a ball $B_R(z_0)$ write
\begin{equation}\label{crit:remaining-radius}
 d(\xi)=R-\rho(z_0^{-1}\circ\xi).
\end{equation}
We apply the following doubling lemma to
$\Theta=\varepsilon^{1/2}v^{1/n}$ to obtain \eqref{crit:core}.

\begin{lemma}\label{crit:doubling-point}
Let $\Theta>0$ be continuous on $B_R(z_0)$. If
$d(y)\Theta(y)>4$ for some $y\in B_R(z_0)$, then there exists
$z\in B_R(z_0)$ such that $\Theta(z)\geq\Theta(y)$,
$B_{2/\Theta(z)}(z)\subset B_R(z_0)$ and \eqref{crit:doubling} holds.
\end{lemma}

\begin{proof}
Let $D=B_R(z_0)$. By the triangle inequality,
\[
 \operatorname{dist}(y,\HH\setminus D)
 =\inf_{\xi\notin D}\rho(y^{-1}\circ\xi)
 \geq R-\rho(z_0^{-1}\circ y)=d(y).
\]
Thus $\Theta(y)\operatorname{dist}(y,\HH\setminus D)>4$.
Apply \cite[Lemma~5.1]{PQS2007} in the complete Kor\'anyi metric
with $M=\Theta$, $k=2$ and the closed ambient set equal to $\HH$.
The point $z$ given by that lemma satisfies
$\Theta(z)\operatorname{dist}(z,\HH\setminus D)>4$, so the
whole ball in \eqref{crit:doubling} lies in $D$.
\end{proof}

When $\varepsilon^nv$ is bounded, comparing \eqref{crit:core} with
\eqref{crit:local-integral} on a small ball gives the following
local bound in terms of the value at its center.

\begin{lemma}\label{crit:local-boundedness}
Given $C_0,M>0$, there exists $r_0=r_0(n,C_0,M)>0$ such that
if $0<r\leq r_0$ and $v>0$ solves \eqref{crit:scaled-equation}
with $\varepsilon>0$ in $B_{8r}(z)$, then
\[
 \varepsilon^nv\leq C_0\quad\text{in }B_{8r}(z),\qquad v(z)\leq M
\]
imply
\begin{equation}\label{crit:local-upper-bound}
 \sup_{B_{r/4}(z)}v\leq Cv(z)\leq CM,\qquad C=C(n).
\end{equation}
\end{lemma}

\begin{proof}
Choose $r_0$ so small that $C_*Mr_0^{Q-2}<c_1/C_0$, where $C_*$
is the constant in \eqref{crit:local-integral}. Then
\[
 \varepsilon\int_{B_r(z)}v^q\,d\xi
 \leq C_*r^{Q-2}v(z)<\frac{c_1}{C_0}.
\]
We claim that $\Theta=\varepsilon^{1/2}v^{1/n}\leq8/r$ throughout
$B_{r/2}(z)$. Otherwise, some $y\in B_{r/2}(z)$ satisfies
$d(y)\Theta(y)>4$ for the weight of $B_r(z)$, since $d(y)>r/2$.
By Lemma~\ref{crit:doubling-point} we can choose $\zeta$ such that
\[
 B_{2/\Theta(\zeta)}(\zeta)\subset B_r(z),\qquad
 \Theta\leq2\Theta(\zeta)\quad\text{in }B_{2/\Theta(\zeta)}(\zeta).
\]
Since $c_0<1$, the ball in \eqref{crit:core} centered at $\zeta$
is contained in $B_r(z)$. Hence
\[
 \varepsilon\int_{B_r(z)}v^q\,d\xi
 \geq\varepsilon\int_{B_{c_0/\Theta(\zeta)}(\zeta)}v^q\,d\xi
 \geq\frac{c_1}{\varepsilon^nv(\zeta)}
 \geq\frac{c_1}{C_0},
\]
contradicting the preceding upper estimate.

Write $-\Delta_Hv=\Theta^2v$ and set
$V(\xi)=v(z\circ\delta_r\xi)$. Then
\[
 -\Delta_HV=aV\quad\text{in }B_{1/2},\qquad
 a(\xi)=r^2\Theta(z\circ\delta_r\xi)^2\leq64 .
\]
The Harnack inequality on this fixed ball gives
\[
 \sup_{B_{r/4}(z)}v=\sup_{B_{1/4}}V
 \leq C\inf_{B_{1/4}}V\leq CV(0)=Cv(z),
\]
with $C$ depending only on $n$, proving \eqref{crit:local-upper-bound}.
\end{proof}

The following lemma extends the bubble comparison to radius
$\sigma_j=o(R_j)$ and will give a product bound for pointwise values
and spherical minima.

\begin{lemma}\label{crit:tail}
Suppose $R_j,\sigma_j\to\infty$ and $\sigma_j/R_j\to0$. Let
\[
 -\Delta_Hv_j=v_j^q,\qquad 0<v_j\leq C_0\quad\text{in }B_{4R_j},
 \qquad v_j(0)=1,
\]
where $C_0$ is independent of $j$. If $v_j\to\mathcal B$ in
$C^\infty_{\mathrm{loc}}(\HH)$, then for every fixed $\vartheta>1$,
\[
 v_j<\vartheta\mathcal B\quad\text{in }B_{\sigma_j}
\]
for all sufficiently large $j$.
\end{lemma}

\begin{proof}
If the conclusion fails, along a subsequence there exists
$\xi_j\in B_{\sigma_j}$ such that
\(
v_j(\xi_j)\geq\vartheta\mathcal B(\xi_j).
\)
At the origin,
\(
v_j(0)<\vartheta\mathcal B(0).
\)
Define the first contact radius
\[
s_j:=\min\left\{
\rho(\xi):\xi\in\overline{B_{\sigma_j}},
\ v_j(\xi)\geq\vartheta\mathcal B(\xi)
\right\}.
\]
The minimum is positive since the inequality at the origin is strict.
At a minimizing point $\delta_{s_j}e_j$, with $e_j\in\partial B_1$,
we must have equality. Otherwise, by continuity along
$s\mapsto\delta_se_j$, a smaller radius would belong to the set
in the definition of $s_j$. Thus
\begin{equation}\label{crit:contact}
v_j<\vartheta\mathcal B
\quad\text{in }B_{s_j},
\qquad
v_j(\delta_{s_j}e_j)
=\vartheta\mathcal B(\delta_{s_j}e_j).
\end{equation}
Since $v_j\to\mathcal B$ locally uniformly, for any fixed $R>0$
we have
\[
v_j<\vartheta\mathcal B
\quad\text{in }\overline{B_R}
\]
for all sufficiently large $j$. Thus $s_j>R$ for every fixed $R$
eventually, so $s_j\to\infty$. Since $s_j\leq\sigma_j$ and
$\sigma_j/R_j\to0$, we also have $s_j/R_j\to0$.

Define
\[
W_j(\xi)=s_j^{2n}v_j(\delta_{s_j}\xi),
\qquad
L_j=\frac{R_j}{s_j}.
\]
Then $L_j\to\infty$, and homogeneity gives
\[
-\Delta_HW_j(\xi) =s_j^{2n+2}v_j^q(\delta_{s_j}\xi) =s_j^{2n+2-2nq}W_j^q(\xi) =s_j^{-2}W_j^q(\xi)\quad\text{in }B_{4L_j}.
\]
The bound $v_j\leq C_0$ gives
\[
s_j^{-2n}W_j(\xi)
=v_j(\delta_{s_j}\xi)\leq C_0
\quad\text{in }B_{4L_j}.
\]
For each $\xi\in B_1\setminus\{0\}$, \eqref{crit:contact} and
\eqref{crit:bubbletail} give
\[
W_j(\xi)\leq\vartheta s_j^{2n}\mathcal B(\delta_{s_j}\xi)\leq\vartheta b_n s_j^{2n}\Gamma(\delta_{s_j}\xi)=\vartheta b_n\Gamma(\xi).
\]
Thus $W_j$ is uniformly bounded on every compact
subset of $B_1\setminus\{0\}$.
By Lemma~\ref{prelim:compactness}, after passing to a subsequence, we have
\[
W_j\longrightarrow W
\quad\text{in }C^1_{\mathrm{loc}}(B_1\setminus\{0\}),
\]
where $W$ satisfies
\[
-\Delta_HW=0
\quad\text{in }B_1\setminus\{0\}.
\]
To identify the singular coefficient of $W$, we prove convergence
of the rescaled nonlinear mass:
\[
s_j^{-2}W_j^q\,d\xi
\rightharpoonup b_n\delta_0
\quad\text{in }B_1.
\]
For $\varphi\in C_c(B_1)$, the change of variables
$y=\delta_{s_j}\xi$ gives
\[
\int_{B_1}s_j^{-2}W_j^q(\xi) \varphi(\xi)\,d\xi =\int_{B_1}s_j^Q v_j^q(\delta_{s_j}\xi)\varphi(\xi)\,d\xi =\int_{B_{s_j}}v_j^q(y) \varphi(\delta_{1/s_j}y)\,dy.
\]
Since $s_j\to\infty$ and $v_j\to\mathcal B$
locally uniformly, we have
\[
v_j^q(y)\varphi(\delta_{1/s_j}y)
\longrightarrow\mathcal B^q(y)\varphi(0)
\]
for every fixed $y\in\mathbb H^n$.
Moreover, by the definition of $s_j$,
\[
v_j^q\leq\vartheta^q\mathcal B^q
\quad\text{in }B_{s_j}.
\]
Extend the integrands by zero outside $B_{s_j}$. Since
$\mathcal B^q\in L^1(\mathbb H^n)$, dominated convergence
and \eqref{crit:bubbletail} give
\[
\begin{aligned}
\lim_{j\to\infty}
\int_{B_1}s_j^{-2}W_j^q\varphi\,d\xi
&=\varphi(0)\int_{\mathbb H^n}\mathcal B^q\,dy =b_n\varphi(0).
\end{aligned}
\]
On the other hand, since
\[
0<W_j\leq\vartheta b_n\Gamma
\quad\text{in }B_1\setminus\{0\}
\]
and $\Gamma\in L^1(B_1)$, the dominated convergence
theorem also yields
\[
W_j\longrightarrow W\quad\text{in }L^1(B_1).
\]
In particular, for any $\varphi\in C_c^\infty(B_1)$ we have
\[
 \int_{B_1}W(-\Delta_H\varphi)\,d\xi =\lim_{j\to\infty}\int_{B_1}W_j(-\Delta_H\varphi)\,d\xi =\lim_{j\to\infty}\int_{B_1}s_j^{-2}W_j^q\varphi\,d\xi =b_n\varphi(0).
\]
Thus the distributional equation across the pole is
\[
-\Delta_HW=b_n\delta_0
\quad\text{in }\mathcal D'(B_1).
\]
Since $-\Delta_H\Gamma=\delta_0$, it follows that
\[
-\Delta_H\left(W-b_n\Gamma\right)=0
\quad\text{in }\mathcal D'(B_1).
\]
By hypoellipticity, there exists
$g\in C^\infty(B_1)$ satisfying $-\Delta_Hg=0$
in $B_1$ such that
\[
W=b_n\Gamma+g
\quad\text{in }B_1\setminus\{0\}.
\]
Fix $r\in(0,1)$. Since $W_j$ is a smooth solution of
\eqref{crit:scaled-equation} in $B_{4L_j}$ with coefficient
$s_j^{-2}$, Lemma~\ref{crit:flux} gives
\[
P_{s_j^{-2}}(W_j,r)=0
\]
for all sufficiently large $j$.
Using the $C^1$ convergence of $W_j$ to $W$
in a neighborhood of $\partial B_r$ and
$s_j^{-2}\to0$, we obtain
\[
P_0(W,r)=\lim_{j\to\infty}
P_{s_j^{-2}}(W_j,r)=0.
\]
By Lemma~\ref{crit:pole-flux-lemma}, we have
\[
0=P_0(W,r)=-nb_n g(0).
\]
It follows that $g(0)=0$.

To show that $g\geq0$, we use positivity of $W_j$ on expanding
balls to prove $W\geq b_n\Gamma$ in $B_1\setminus\{0\}$.
Fix $\eta\in(0,b_n)$. Since $W=b_n\Gamma+g$
and $g$ is smooth near the origin, we have
\[
\lim_{\xi\to0}\frac{W(\xi)}{\Gamma(\xi)}=b_n.
\]
Hence, for any sufficiently small $r_\eta>0$,
\[
W\geq\left(b_n-\frac{\eta}{2}\right)\Gamma
\quad\text{on }\partial B_{r_\eta}.
\]
By the uniform convergence of $W_j$ to $W$
on $\partial B_{r_\eta}$, we obtain
\[
W_j\geq\left(b_n-\eta\right)\Gamma
\quad\text{on }\partial B_{r_\eta}
\]
for all sufficiently large $j$.
Define
\[
\Phi_j(\xi):=\left(b_n-\eta\right)
\left(\Gamma(\xi)-c_QL_j^{-2n}\right).
\]
Since $\Phi_j$ is harmonic away from the origin,
we have
\[
-\Delta_H(W_j-\Phi_j)
=s_j^{-2}W_j^q\geq0
\quad\text{in }B_{L_j}\setminus\overline B_{r_\eta}.
\]
Moreover,
\[
W_j\geq\left(b_n-\eta\right)\Gamma\geq\Phi_j
\quad\text{on }\partial B_{r_\eta},
\]
and
\[
W_j>0=\Phi_j
\quad\text{on }\partial B_{L_j}.
\]
The maximum principle gives
\[
W_j(\xi)\geq\left(b_n-\eta\right)
\left(\Gamma(\xi)-c_QL_j^{-2n}\right)
\quad\text{in }B_{L_j}\setminus\overline B_{r_\eta}.
\]
For any fixed $\xi\in B_1\setminus\{0\}$,
we may choose $r_\eta<\rho(\xi)$.
Letting $j\to\infty$ and using $L_j\to\infty$,
we obtain
\[
W(\xi)\geq\left(b_n-\eta\right)\Gamma(\xi).
\]
Since $\eta>0$ is arbitrary, we conclude that
\[
W\geq b_n\Gamma
\quad\text{in }B_1\setminus\{0\}.
\]
Consequently, $g=W-b_n\Gamma\geq0$ in $B_1$.
Since $g$ is harmonic in $B_1$ and $g(0)=0$,
the strong maximum principle yields $g\equiv0$.
Therefore,
\[
W=b_n\Gamma
\quad\text{in }B_1\setminus\{0\}.
\]
The convergence so far holds only on compact subsets of
$B_1\setminus\{0\}$, whereas $e_j\in\partial B_1$.
To pass to the limit there, we combine the value at $e_j$
with the bound on $s_j^{-2n}W_j$ in the larger ball.
By \eqref{crit:contact}, the definition of $W_j$,
and \eqref{crit:bubbletail}, we have
\[
W_j(e_j)
=\vartheta s_j^{2n}\mathcal B(\delta_{s_j}e_j)
\leq\vartheta b_n\Gamma(e_j)
=\vartheta(4n^2)^n=:M.
\]
Recall that
\[
-\Delta_HW_j=s_j^{-2}W_j^q,
\qquad s_j^{-2n}W_j\leq C_0
\quad\text{in }B_{4L_j}.
\]
Fix $r>0$ sufficiently small, independently of $j$,
so that $r\leq r_0$ in Lemma~\ref{crit:local-boundedness}
with these values of $C_0$ and $M$, and $r<1/2$.
Since $L_j\to\infty$ and $\rho(e_j)=1$, we have
$B_{8r}(e_j)\subset B_{4L_j}$ for all sufficiently large $j$.
Applying Lemma~\ref{crit:local-boundedness} with
$v=W_j$, $z=e_j$ and $\varepsilon=s_j^{-2}$,
we obtain
\[
\sup_{B_{r/4}(e_j)}W_j
\leq CW_j(e_j)\leq CM.
\]
After passing to a subsequence, $e_j\to e\in\partial B_1$.
For all sufficiently large $j$, we have
\[
B_{r/8}(e)\subset B_{r/4}(e_j).
\]
Lemma~\ref{prelim:compactness} gives a further subsequence
along which $W_j$ converges locally
uniformly in $B_{r/8}(e)$ to a continuous function
$\widehat W$.
Since $W_j\to b_n\Gamma$ locally uniformly in
$B_1\setminus\{0\}$, we have
\[
\widehat W=b_n\Gamma
\quad\text{in }B_{r/8}(e)\cap B_1.
\]
Letting $\delta_s e\to e$ as $s\uparrow1$, continuity gives
$\widehat W(e)=b_n\Gamma(e)$. Since $e_j\in B_{r/16}(e)$ for large
$j$, the locally uniform convergence implies
\[
 |W_j(e_j)-\widehat W(e)|
 \leq\sup_{\overline{B_{r/16}(e)}}|W_j-\widehat W|
     +|\widehat W(e_j)-\widehat W(e)|\longrightarrow0 .
\]
Thus $W_j(e_j)\to b_n\Gamma(e)$.
On the other hand, the convergence in \eqref{crit:bubbletail}
is uniform on $\partial B_1$, so \eqref{crit:contact} gives
\[
W_j(e_j)
=\vartheta s_j^{2n}
\mathcal B(\delta_{s_j}e_j)
\longrightarrow\vartheta b_n\Gamma(e).
\]
Since $\vartheta>1$ and $\Gamma(e)>0$,
we obtain a contradiction.
\end{proof}

\subsection{Classification of harmonic limits}

For a fixed critical solution $u$ and $0<r<1$, put
\[
 m(r)=\min_{\rho=r}u,\qquad h(r)=r^nm(r),\qquad
 w_r=\frac{u\circ\delta_r}{m(r)},\qquad \varepsilon_r=h(r)^{2/n}.
\]
The critical dilation satisfies $r^nu\circ\delta_r=h(r)w_r$. We have
$r^2m(r)^{q-1}=\varepsilon_r$, and Lemma~\ref{crit:extension} gives
$a=0$ in the distributional equation \eqref{low:riesz} for $u$.
Consequently,
\[
 -\Delta_Hw_r=\mu_r:=\varepsilon_rw_r^q\,d\xi
 \quad\text{in }\mathcal D'(B_{1/r}),\qquad \min_{\rho=1}w_r=1.
\]

We first bound $w_r$ from below on fixed punctured balls.

\begin{lemma}\label{crit:lowerbound}
For $R\geq2$ and $0<r<1/(2R)$,
\begin{equation}\label{crit:normalizedlower}
 w_r\geq c_R>0\qquad\text{in }B_R\setminus\{0\},
\end{equation}
with a constant $c_R$ independent of $r$.
\end{lemma}

\begin{proof}
Superharmonicity gives $w_r\geq1$ in $B_1$. In the annulus
$1<\rho<2R$, compare $w_r$ with the harmonic function
\[
 \Phi_R(\xi)=\frac{\rho(\xi)^{-2n}-(2R)^{-2n}}{1-(2R)^{-2n}}.
\]
Its boundary values are $1$ and $0$ on the inner and outer spheres,
respectively. Hence $w_r\geq\Phi_R$ in the annulus. Since $\Phi_R$
decreases with $\rho$, we can take
\[
 c_R=\frac{R^{-2n}-(2R)^{-2n}}{1-(2R)^{-2n}}.\qedhere
\]
\end{proof}

We next prove local mass bounds and a product estimate on compact annuli.

\begin{lemma}\label{crit:normalized-estimates}
For each $R\geq2$ and $1<s<Q/(Q-2)$, we have, for all sufficiently
small $r>0$,
\begin{equation}\label{crit:weakbounds}
 w_r\geq c_R\quad\text{in }B_R\setminus\{0\},\qquad
 \int_{B_R}w_r^s\,d\xi+\mu_r(B_R)\leq C_{R,s}.
\end{equation}
For every compact $K\subset\HH\setminus\{0\}$ there is $C_K>0$
such that, for all sufficiently small $r>0$,
\begin{equation}\label{crit:ceiling}
 \varepsilon_r^nw_r(\xi)=r^{2n}m(r)u(\delta_r\xi)\leq C_K
 \qquad(\xi\in K).
\end{equation}
\end{lemma}

\begin{proof}
Let $16R<1/r$. Since $\partial B_1\subset B_{4R}$,
\eqref{crit:local-integral} gives
\[
 \mu_r(B_{2R})\leq C R^{Q-2}\inf_{B_{4R}}w_r\leq C R^{Q-2}.
\]
The Riesz decomposition in $B_{2R}$ \cite[Section~9.4]{BLU2007} gives
\[
 w_r(\xi)=H(\xi)+\int_{B_{2R}}G_{B_{2R}}(\xi,\eta)\,d\mu_r(\eta),
\]
where $H$ is nonnegative and harmonic. Since $H\leq w_r$,
Harnack's inequality gives
$\sup_{B_R}H\leq C\inf_{B_R}H\leq C$.
The Green kernel is bounded above by $\Gamma(\eta^{-1}\circ\xi)$.
Thus \eqref{prelim:measure-potential} gives
\[
 \|w_r-H\|_{L^s(B_R)}
 \leq\|\Gamma\|_{L^s(B_{4R})}\mu_r(B_{2R})\leq C_{R,s}.
\]
Together with \eqref{crit:normalizedlower} this proves
\eqref{crit:weakbounds}.

For the pointwise bound we adapt the argument of
\cite[Section~2.5]{Yang2026}. Along any sequence $t_j\to0^+$
write $w_j=w_{t_j}$, $\varepsilon_j=\varepsilon_{t_j}$ and
$\mu_j=\mu_{t_j}$. If \eqref{crit:ceiling} fails, we may choose
$t_j$ and $\xi_j\in K$ so that
\[
 \xi_j\longrightarrow\xi_*\ne0,\qquad
 \varepsilon_j^n w_j(\xi_j)\longrightarrow\infty.
\]
Fix $D=B_b(\xi_*)\Subset\HH\setminus\{0\}$ and put
$d(\xi)=b-\rho(\xi_*^{-1}\circ\xi)$. Choose $z_j$ such that
\[
 d(z_j)^{2n}w_j(z_j)=\max_{\overline D}d^{2n}w_j.
\]
The maximum is attained in $D$, since $w_j$ is smooth on
$\overline D$ for large $j$ and the weight vanishes on $\partial D$.
Write $H_j=w_j(z_j)$ and $d_j=d(z_j)$. Since $d(\xi_j)\geq b/2$
for large $j$,
\[
 A_j:=\varepsilon_j^n H_jd_j^{2n}
 \geq \varepsilon_j^n w_j(\xi_j)(b/2)^{2n}\longrightarrow\infty.
\]
Set
\[
 \lambda_j=\varepsilon_j^{-1/2}H_j^{-1/n},\qquad
 R_j=\frac{d_j}{8\lambda_j},\qquad
 v_j(\xi)=H_j^{-1}w_j(z_j\circ\delta_{\lambda_j}\xi).
\]
The weight exponent $2n$ gives
\[
 \frac{R_j^{2n}}{H_j}
 =8^{-2n}\varepsilon_j^n H_jd_j^{2n}=8^{-2n}A_j\longrightarrow\infty.
\]
Since $H_j\geq c_D>0$ by \eqref{crit:normalizedlower}, it follows
that $R_j\to\infty$. For $\xi\in B_{4R_j}$ the triangle inequality
gives
\[
 d(z_j\circ\delta_{\lambda_j}\xi)
 \geq d_j-\lambda_j\rho(\xi)\geq d_j/2.
\]
Thus the rescaled points lie in $D$. Left invariance and
homogeneity give
\[
 -\Delta_Hv_j=\varepsilon_j\lambda_j^2H_j^{q-1}v_j^q=v_j^q
 \quad\text{in }B_{4R_j},\qquad v_j(0)=1.
\]
By the maximizing property of $z_j$,
\[
 v_j(\xi)\leq
 \left(\frac{d_j}{d(z_j\circ\delta_{\lambda_j}\xi)}\right)^{2n}
 \leq\left(1-\frac{\rho(\xi)}{8R_j}\right)^{-2n}
 \leq2^{2n}\qquad(\xi\in B_{4R_j}).
\]
In particular $v_j^{q-1}$ is uniformly bounded. Fix $L>0$.
For large $j$ we have $B_{2L}\subset B_{4R_j}$, so Harnack's
inequality for $-\Delta_Hv_j=v_j^{q-1}v_j$ gives
\[
 1=v_j(0)\leq\sup_{B_L}v_j\leq C_L\inf_{B_L}v_j .
\]
Lemma~\ref{prelim:compactness} and a diagonal extraction give
\[
 v_j\longrightarrow v\quad\text{in }C^\infty_{\mathrm{loc}}(\HH),
 \qquad -\Delta_Hv=v^q\quad\text{in }\HH,\qquad v(0)=1.
\]
For each fixed $\xi$, the upper bound
$(1-\rho(\xi)/(8R_j))^{-2n}$ tends to one. Thus $0<v\leq v(0)=1$,
and the classification of entire solutions gives $v=\mathcal B$.

To contradict the lower bound for $w_j$ we need a radius $\sigma_j$
such that $\sigma_j/R_j\to0$ and $H_j\sigma_j^{-2n}\to0$.
The first condition permits the use of Lemma~\ref{crit:tail}.
The second makes the resulting bound tend to zero after multiplication
by $H_j$. Since $R_j^{2n}/H_j\to\infty$, we may choose
\[
 \sigma_j=R_j A_j^{-1/(4n)},\qquad
 \frac{\sigma_j}{R_j}\to0,\qquad
 \sigma_j^{2n}=8^{-2n}A_j^{1/2}H_j\longrightarrow\infty .
\]
Lemma~\ref{crit:tail} with $\vartheta=2$, continuity and
\eqref{crit:bubbletail} give
\[
 v_j\leq 2\mathcal B\leq C\sigma_j^{-2n}
 \qquad\text{on }\partial B_{\sigma_j}.
\]
Scaling back, we obtain
\[
 w_j\leq CH_j\sigma_j^{-2n}=C'A_j^{-1/2}\longrightarrow0
 \quad\text{on }\partial B_{\lambda_j\sigma_j}(z_j).
\]
On the other hand,
\[
 \lambda_j\sigma_j=\frac{d_j}{8}A_j^{-1/(4n)}<d_j
\]
for large $j$, so the sphere lies in $D$. Fixing $R\geq2$ with
$\overline D\subset B_R$, we obtain $w_j\geq c_R$ on this same
sphere by \eqref{crit:normalizedlower}. This contradiction proves
\eqref{crit:ceiling} for arbitrary $t_j\to0^+$.
\end{proof}

When $t_j\to0^+$ and $h(t_j)\to0$, the next lemma describes concentration away from
zero and convergence of spherical minima, including on spheres containing a pole.

\begin{lemma}\label{crit:normalized-convergence}
Let $t_j\to0^+$, $h(t_j)\to0$ and $w_j=w_{t_j}$. After passage to a
subsequence there are a locally finite set
$\mathcal S\subset\HH\setminus\{0\}$ and a nonnegative superharmonic
function $W$ on $\HH$ such that
\[
 w_j\longrightarrow W\quad\text{in }C^1_{\mathrm{loc}}
 \bigl(\HH\setminus(\mathcal S\cup\{0\})\bigr).
\]
The limit is positive and harmonic there, and each $z\in\mathcal S$
is a nonremovable singularity of $W$. Moreover,
\begin{equation}\label{crit:minconvergence}
 \min_{\rho=s}w_j\longrightarrow\min_{\rho=s}W
 \quad\text{locally uniformly for } s>0,\qquad
 \min_{\rho=1}W=1.
\end{equation}
\end{lemma}

\begin{proof}
After a diagonal extraction, \eqref{crit:weakbounds} gives
$\mu_j=\mu_{t_j}\rightharpoonup\mu_*$ against compactly supported
continuous functions, with $\mu_*$ a locally finite Radon measure.
For $\varepsilon_j=\varepsilon_{t_j}$, put
\[
 \Theta_j=\varepsilon_j^{1/2}w_j^{1/n},\qquad
 -\Delta_Hw_j=\Theta_j^2w_j.
\]
In terms of the original solution,
\[
 \Theta_j(\xi)^n
 =h(t_j)w_j(\xi)=t_j^nu(\delta_{t_j}\xi).
\]
A local bound on $\Theta_j$ suffices to apply Harnack's inequality.
We therefore let $\mathcal S$ consist of the points $z\ne0$ for which
\[
 \limsup_{j\to\infty}\sup_{B_r(z)}\Theta_j=\infty
 \qquad\text{for every sufficiently small }r>0.
\]
We claim that $\mu_*(\{z\})$, for $z\in\mathcal S$, is bounded below
by a positive constant on each compact annulus. For $0<a<b$, set
\[
 K=\{a\leq\rho\leq b\},\qquad \widetilde K=\{a/2\leq\rho\leq2b\}.
\]
By \eqref{crit:ceiling}, $\varepsilon_j^nw_j\leq C_{\widetilde K}$
on $\widetilde K$ for large $j$. Fix $z\in\mathcal S\cap K$ and choose
any $r>0$ small enough that
$\overline{B_r(z)}\subset\widetilde K$. For infinitely many $j$ there
exists $y_j\in B_{r/2}(z)$ with $\Theta_j(y_j)>8/r$. Hence
$(r-\rho(z^{-1}\circ y_j))\Theta_j(y_j)>4$.
Lemma~\ref{crit:doubling-point} gives a point $z_j$ satisfying
\eqref{crit:doubling} for $\Theta_j$, with
$B_{2/\Theta_j(z_j)}(z_j)\subset B_r(z)$. By \eqref{crit:core},
\[
 \mu_j(B_r(z))
 \geq\varepsilon_j\int_{B_{c_0/\Theta_j(z_j)}(z_j)} w_j^q\,d\xi
 \geq\frac{c_1}{\varepsilon_j^nw_j(z_j)}
 \geq\frac{c_1}{C_{\widetilde K}}.
\]
For each fixed $r$ this estimate holds along a subsequence that
may depend on $r$. The weak limit $\mu_*$ is the same for every
such subsequence. Using the upper bound for compact sets under
weak convergence, we obtain
\[
 \mu_*(\overline{B_r(z)})\geq
 \limsup_{j\to\infty}\mu_j(\overline{B_r(z)})\geq c_1/C_{\widetilde K}.
\]
The right-hand side is independent of $r$ and $z$. Sending
$r\downarrow0$ yields
\[
 \mu_*(\{z\})\geq c_1/C_{\widetilde K},\qquad
 \#(\mathcal S\cap K)\leq c_1^{-1}C_{\widetilde K}\mu_*(K)<\infty.
\]

For each $z\notin\mathcal S\cup\{0\}$, we may choose $r>0$ such
that $\overline{B_{2r}(z)}$ avoids the exceptional set and
\[
 \sup_{B_{2r}(z)}\Theta_j^2\leq C_{z,r}
\]
for all sufficiently large $j$. Fix $1<s<Q/(Q-2)$. Harnack's
inequality for $-\Delta_Hw_j=\Theta_j^2w_j$ and
\eqref{crit:weakbounds} then give
\[
 \sup_{B_r(z)}w_j\leq C\inf_{B_r(z)}w_j
 \leq C|B_r|^{-1/s}\|w_j\|_{L^s(B_r(z))}\leq C_{z,r,s}.
\]
A finite covering gives a uniform upper bound on every compact
subset of $\HH\setminus(\mathcal S\cup\{0\})$.
Lemma~\ref{prelim:compactness} and a diagonal extraction yield
the asserted $C^1$ convergence. The lower bound in
\eqref{crit:weakbounds} gives $W>0$ there, and
$\varepsilon_j w_j^q\to0$ locally uniformly gives $\Delta_HW=0$.

To identify the Riesz measure of $W$ we need convergence across the
exceptional set, which may accumulate at the origin. For each
measurable $E\subset B_R$, H\"older's inequality gives
\[
 \int_E w_j\,d\xi\leq |E|^{1-1/s}\|w_j\|_{L^s(B_R)}
 \leq C_{R,s}|E|^{1-1/s}.
\]
As $s>1$, the family is uniformly integrable on $B_R$. The exceptional
set is countable, so convergence holds almost everywhere. Vitali's
theorem now gives $w_j\to W$ in $L^1_{\mathrm{loc}}(\HH)$. Hence for
every $\varphi\in C_c^\infty(\HH)$,
\[
 \int_{\HH}W(-\Delta_H\varphi)\,d\xi =\lim_{j\to\infty}\int_{B_{1/t_j}}w_j(-\Delta_H\varphi)\,d\xi =\lim_{j\to\infty}\int_{B_{1/t_j}}\varphi\,d\mu_j =\int_{\HH}\varphi\,d\mu_*.
\]
Thus $-\Delta_HW=\mu_*$ on the whole group, with
$\operatorname{supp}\mu_*\subset\mathcal S\cup\{0\}$ by harmonicity
elsewhere. Take the superharmonic representative of $W$.

For $z\in\mathcal S$, a sufficiently small ball centered at $z$ contains
no other exceptional point. In this ball B\^ocher's theorem
\cite[Theorem~1.9]{BLT2014} gives
\[
 W(\xi)=a_z\Gamma(z^{-1}\circ\xi)+g_z(\xi),
 \qquad a_z=\mu_*(\{z\})>0,
\]
with $g_z$ harmonic across $z$. The coefficient follows by
applying $-\Delta_H$ to the representation in distributions. We set
$W(z)=+\infty$ at these poles when taking spherical minima.

For \eqref{crit:minconvergence} we adapt \cite[(2.26)]{Yang2026} to gauge spheres.
In the compact annulus $K=\{a\leq\rho\leq b\}$, each pole $z$
excludes only one direction $\delta_{1/\rho(z)}z$ on $\partial B_1$.
Since there are finitely many such poles, we can choose
$\omega\in\partial B_1$ for which the curve
$\{\delta_s\omega:a\leq s\leq b\}$ avoids $\mathcal S$.
Uniform convergence on this curve gives $M>0$ such that
\[
 \min_{\rho=s}w_j\leq w_j(\delta_s\omega)\leq M,\qquad
 \min_{\rho=s}W\leq W(\delta_s\omega)\leq M
 \qquad(a\leq s\leq b)
\]
for all large $j$.

Since $W(\xi)\to\infty$ as $\xi\to z$ for each $z\in\mathcal S\cap K$,
we may choose disjoint closed balls around these poles on which
$W>M+2$. We take the balls small enough to avoid the origin and
all other poles. Uniform convergence on their boundaries gives
$w_j>M+1$ there for large $j$, and the maximum principle gives the
same bound throughout the balls. Removing their interiors from $K$
therefore leaves a fixed compact set $K'$ containing all the
minimizing points for $w_j$ and $W$. Consequently,
\[
 \sup_{a\leq s\leq b}
 \left|\min_{\rho=s}w_j-\min_{\rho=s}W\right|
 \leq\sup_{K'}|w_j-W|\longrightarrow0.
\]
Taking $s=1$ gives $\min_{\rho=1}W=1$.
\end{proof}

The Pohozaev flux now determines the possible harmonic limits.

\begin{lemma}\label{crit:smallminimum}
Under the hypotheses of Lemma~\ref{crit:normalized-convergence},
the flux $P_1(u)$ vanishes. Every limit $W$ in that lemma satisfies
either $W\equiv1$ or
\[
 W(\xi)=a\Gamma(z^{-1}\circ\xi)
 \quad(\xi\ne z),\qquad a>0,\quad z\in\HH.
\]
\end{lemma}

\begin{proof}
Put $U_j=t_j^nu\circ\delta_{t_j}=h(t_j)w_j$ and
$\varepsilon_j=h(t_j)^{q-1}$. Under multiplication of the function
by a positive constant $c$, the quadratic and nonlinear terms in
\eqref{crit:J} acquire the factors $c^2$ and $c^{q+1}$, respectively.
Combining $P_1(cv,R)=c^2P_{c^{q-1}}(v,R)$ with
\eqref{eq:crit:dilation-flux} and $n(q-1)=2$ gives
\[
 P_1(U_j,R) =t_j^{2n}P_{t_j^2}(u\circ\delta_{t_j},R) =(t_jR)^{2n}P_{(t_jR)^2}(u\circ\delta_{t_jR},1) =P_1(u,t_jR).
\]
Since the latter flux is independent of the radius,
\begin{equation}\label{crit:fluxscaling}
 P_1(u)=P_1(U_j,R)=h(t_j)^2P_{\varepsilon_j}(w_j,R)
 \qquad(t_jR<1).
\end{equation}

By local finiteness we can choose $1<R<2$ so that $\partial B_R$
avoids $\mathcal S$. On this sphere $w_j$ converges in $C^1$ and
$\varepsilon_j\to0$. Hence
\[
 P_{\varepsilon_j}(w_j,R)\longrightarrow P_0(W,R).
\]
The right side of \eqref{crit:fluxscaling} therefore tends to zero,
so $P_1(u)=0$. Since $h(t_j)>0$, the same identity now gives
$P_{\varepsilon_j}(w_j,R)=0$ for each sufficiently large $j$.
Passing to the limit once more gives $P_0(W,R)=0$.

If $z\in\mathcal S$, take $r>0$ so small that
$\overline{B_r(z)}$ contains no other exceptional point and avoids
zero. For large $j$ the solution $w_j$ is smooth on this closed ball,
so Lemma~\ref{crit:flux} gives
\[
 P_0(W,r;z)=\lim_{j\to\infty}P_{\varepsilon_j}(w_j,r;z)=0.
\]
By Lemma~\ref{crit:normalized-convergence}, $z$ is a nonremovable
singularity of $W$ and $W$ is superharmonic on the whole group.
Lemma~\ref{crit:single-pole-rigidity} therefore gives
\[
 W(\xi)=a\Gamma(z^{-1}\circ\xi)\qquad(\xi\ne z)
\]
for some $a>0$. In particular $W$ has no other pole, including at
the origin.

If $\mathcal S=\varnothing$, the only possible pole is at zero.
If it is nonremovable, the same rigidity lemma applies since
$P_0(W,R)=0$. Otherwise $W$ is positive and harmonic on $\HH$.
By the Liouville theorem for nonnegative harmonic functions
\cite[Theorem~5.8.1]{BLU2007}, $W$ is constant, hence equal to one by
\eqref{crit:minconvergence}.
\end{proof}

The following geometric lemma guides the choice of the second sequence of radii
in Proposition~\ref{crit:upper}.

\begin{lemma}\label{crit:geometry}
For either form of $W$ in Lemma~\ref{crit:smallminimum}, the function
\[
 F_W(r)=r^n\min_{\rho(\xi)=r}W(\xi)
\]
has no local minimum on $(0,\infty)$. If the pole is at $z\ne0$,
then $F_W$ is strictly increasing on $(0,\rho(z))$ and strictly
decreasing on $(\rho(z),\infty)$.
\end{lemma}

\begin{proof}
For $W$ a positive constant or a positive multiple of $\Gamma$,
$F_W$ is a positive multiple of $r^n$ or $r^{-n}$, respectively.
For $W=b\Gamma(z^{-1}\circ\cdot)$ with $z\ne0$, put $d=\rho(z)$
and $\widehat z=\delta_{1/d}z$. If $\rho(\xi)=s$, then
$\rho(\delta_d\xi)=ds$ and
\(
 z^{-1}\circ\delta_d\xi
 =\delta_d(\widehat z^{-1}\circ\xi).
\)
By the homogeneity of $\Gamma$,
\[
 F_W(ds) =b(ds)^n\min_{\rho(\xi)=s}\Gamma(z^{-1}\circ\delta_d\xi) =bd^{-n}s^n\min_{\rho(\xi)=s}\Gamma(\widehat z^{-1}\circ\xi).
\]
We may therefore take $b=1$ and $\rho(z)=1$. Since unitary changes
of the horizontal coordinates preserve both the group law and $\rho$,
we can write
\[
 z=(ae_1,t_0),\qquad a\geq0,\qquad a^4+t_0^2=1.
\]
Since $\Gamma$ decreases with the gauge, the spherical minimum of $W$
is attained where the distance from $z$ is largest. Write
\[
 D_z(r)=\max_{\rho(\xi)=r}\rho(z^{-1}\circ\xi),\qquad
 F_W(r)=c_Q\left(\frac{D_z(r)^2}{r}\right)^{-n}.
\]
First maximize over horizontal directions at fixed horizontal length
and central coordinate.

Write $\xi=(w,t)$, $|w|=\ell$, and $w_1=x+iy$. Then
\[
 z^{-1}\circ\xi=(w-ae_1,t-t_0+2ay),
\]
and hence
\[
 \rho(z^{-1}\circ\xi)^2 =\sqrt{(a^2+\ell^2-2ax)^2+(t-t_0+2ay)^2} =\big|(a^2+\ell^2,t-t_0)+2a(-x,y)\big|_{\mathbb R^2}.
\]
Since $x^2+y^2\leq\ell^2$, the triangle inequality in $\mathbb R^2$
gives
\[
 \rho(z^{-1}\circ\xi)^2 \leq\sqrt{(a^2+\ell^2)^2+(t-t_0)^2}+2a\sqrt{x^2+y^2} \leq\sqrt{(a^2+\ell^2)^2+(t-t_0)^2}+2a\ell.
\]
For $a\ell>0$, equality in both inequalities is attained by choosing
$w=(x+iy)e_1$ with
\[
 (-x,y)=\ell\,\frac{(a^2+\ell^2,t-t_0)}
 {\sqrt{(a^2+\ell^2)^2+(t-t_0)^2}}.
\]
If $a\ell=0$, the second vector vanishes for every choice of $w$.
We conclude that
\begin{equation}\label{crit:phase}
 \max_{|w|=\ell}\rho(z^{-1}\circ(w,t))^2
 =\sqrt{(a^2+\ell^2)^2+(t-t_0)^2}+2a\ell.
\end{equation}

On $\partial B_r$ we have $\ell^4+t^2=r^4$, so write
$\ell^2=r^2\sin\theta$ and $t=r^2\cos\theta$ for $0\leq\theta\leq\pi$.
Using $a^4+t_0^2=1$, we obtain
\[
 \frac{(a^2+\ell^2)^2+(t-t_0)^2}{r^2}
 =r^2+r^{-2}+2(a^2\sin\theta-t_0\cos\theta).
\]
The second term on the right of \eqref{crit:phase}, after division
by $r$, is $2a\sqrt{\sin\theta}$ and is independent of $r$.
Taking the maximum in $\theta$ now gives
\[
 \frac{D_z(r)^2}{r}=H_z(r^2+r^{-2}),
\]
where
\[
 H_z(S)=\max_{0\leq\theta\leq\pi}
 \left\{\sqrt{S+2(a^2\sin\theta-t_0\cos\theta)}
                   +2a\sqrt{\sin\theta}\right\},\qquad S\geq2.
\]
The radicand is nonnegative because
$|a^2\sin\theta-t_0\cos\theta|\leq(a^4+t_0^2)^{1/2}=1$.
Denote the expression in braces by $G(S,\theta)$. The maximum over
the compact interval $[0,\pi]$ depends continuously on $S$.
For $2\leq S_1<S_2$, let $\theta_1$ maximize $G(S_1,\cdot)$. Then
\[
 H_z(S_1)=G(S_1,\theta_1)<G(S_2,\theta_1)\leq H_z(S_2).
\]
Thus $H_z$ is strictly increasing. Recalling the formula for $F_W$,
we obtain
\(
 F_W(r)=c_QH_z(r^2+r^{-2})^{-n}.
\)
The argument $r^2+r^{-2}$ decreases strictly on $(0,1)$ and
increases strictly on $(1,\infty)$. It follows that $F_W$ increases
strictly up to $r=1$ and decreases strictly thereafter. Restoring
the original scale puts the unique maximum at $r=\rho(z)$.
\end{proof}

\subsection{Proof of Theorem~\ref{thm:critical}}\label{crit:proof}

The product estimate \eqref{crit:ceiling} allows us to apply
Lemma~\ref{crit:smallminimum} before obtaining annular Harnack estimates.

\begin{proposition}\label{crit:upper}
Every positive solution of \eqref{eq:main} with $p=p_{\mathrm c}$
satisfies
\[
 u(\xi)\leq C\rho(\xi)^{-n}
 \qquad (0<\rho(\xi)<1/2)
\]
for a constant $C$ depending on $u$ and $n$.
\end{proposition}

\begin{proof}
Suppose there exist $x_j\to0$ such that
\[
 r_j=\rho(x_j),\qquad K_j=r_j^n u(x_j)\longrightarrow\infty.
\]
Write $\omega_j=\delta_{1/r_j}x_j$. Passing to a subsequence,
we may assume that $\omega_j\to z\in\Sigma$. Applying
\eqref{crit:ceiling} on the unit sphere gives
\[
 h(r_j)K_j=r_j^{2n}m(r_j)u(\delta_{r_j}\omega_j)\leq C_\Sigma.
\]
In particular,
\begin{equation}\label{crit:badsmall}
 h(r_j)\longrightarrow0 .
\end{equation}
For the first normalization set
\[
 w_j=\frac{u\circ\delta_{r_j}}{m(r_j)}.
\]
Lemmas~\ref{crit:normalized-convergence} and~\ref{crit:smallminimum}
give a limit $W$ and an exceptional set $\mathcal S$ after further
extraction. At the points $\omega_j$ we have
\[
 w_j(\omega_j)=\frac{K_j}{h(r_j)}\longrightarrow\infty .
\]
If $z\notin\mathcal S$, local uniform convergence near $z\ne0$
would bound these values. Hence $z\in\mathcal S$ and is a
nonremovable pole of $W$. The classification in
Lemma~\ref{crit:smallminimum} now gives
\[
 W(\xi)=a\Gamma(z^{-1}\circ\xi),\qquad a>0,\qquad \rho(z)=1.
\]

Fix $s>0$ and take $j$ large enough that $r_js<1$.
Since $\delta_{r_j}$ maps $\partial B_s$
onto $\partial B_{r_js}$, we have
\[
 \min_{\rho=s}w_j
 =\frac{1}{m(r_j)}\min_{\rho=s}u(\delta_{r_j}\xi)
 =\frac{m(r_js)}{m(r_j)}.
\]
Multiplication by $s^n$ and \eqref{crit:minconvergence} give
\begin{equation}\label{crit:firstshape}
 \frac{h(r_js)}{h(r_j)}
 =s^n\min_{\rho=s}w_j
 \longrightarrow F_W(s)=s^n\min_{\rho=s}W
\end{equation}
locally uniformly for $s>0$. In particular, $F_W(1)=1$.
The pole lies on $\partial B_1$, so Lemma~\ref{crit:geometry}
shows that $F_W$ has its strict maximum at $1$.

For the second normalization we choose a minimum point $s_j$ of
$h$ between $r_{j+1}$ and $r_j$. To obtain a local minimum in the
limit, we need $h(s_jt)\geq h(s_j)$ on a fixed interval of $t$
about $1$. We therefore have to keep $s_j$ away from both endpoints
by a fixed factor. Pass to a
subsequence with $r_{j+1}<r_j/4$. Since $h(r)$ is the minimum of
$r^nu(\delta_r\omega)$ over the fixed compact sphere
$\rho(\omega)=1$, it is continuous. Thus we may choose
$s_j\in[r_{j+1},r_j]$ such that
\[
 h(s_j)=\min_{r_{j+1}\leq r\leq r_j}h(r).
\]
Since $F_W$ is continuous and $F_W(1)>\max\{F_W(2),F_W(1/2)\}$,
there exists $1<c_*<2$ such that
\[
 \min_{1\leq s\leq c_*}F_W(s)>F_W(2),\qquad
 \min_{1/c_*\leq s\leq1}F_W(s)>F_W(1/2).
\]
Applying the uniform convergence in \eqref{crit:firstshape} at
$r_{j+1}$ for the first inequality and at $r_j$ for the second,
we find that, for all sufficiently large $j$,
\[
 h(r)>h(2r_{j+1})\quad(r_{j+1}\leq r\leq c_*r_{j+1}), \qquad h(r)>h(r_j/2)\quad(r_j/c_*\leq r\leq r_j).
\]
Both comparison radii $2r_{j+1}$ and $r_j/2$ lie in
$[r_{j+1},r_j]$, so $s_j$ belongs to neither endpoint interval.
Hence $s_jt\in[r_{j+1},r_j]$ whenever $c_*^{-1}\leq t\leq c_*$.
Since $0<h(s_j)\leq h(r_j)$, we conclude that
\begin{equation}\label{crit:interior-scales}
 c_* r_{j+1}<s_j<r_j/c_*,\qquad
 h(s_j)\longrightarrow0,\qquad
 \frac{h(s_jt)}{h(s_j)}\geq1\quad(c_*^{-1}\leq t\leq c_*).
\end{equation}
We now normalize a second time at $s_j$. Since $s_j\to0$ and
$h(s_j)\to0$, Lemmas~\ref{crit:normalized-convergence}
and~\ref{crit:smallminimum} apply to
\[
 \widehat w_j(\xi)=\frac{u(\delta_{s_j}\xi)}{m(s_j)}.
\]
After passing to a subsequence, we obtain a limit $W_*$ which is
either constant or a positive multiple of a translated fundamental
solution. As in \eqref{crit:firstshape},
\[
 \frac{h(s_jt)}{h(s_j)}
 =t^n\min_{\rho=t}\widehat w_j
 \longrightarrow F_{W_*}(t)=t^n\min_{\rho=t}W_*
\]
locally uniformly for $t>0$. Passing to the limit in
\eqref{crit:interior-scales} gives
\[
 F_{W_*}(t)\geq1=F_{W_*}(1)\qquad(c_*^{-1}\leq t\leq c_*).
\]
Thus $F_{W_*}$ has a local minimum at $1$, contradicting
Lemma~\ref{crit:geometry} for both possible forms of $W_*$.
The upper bound follows near zero, and positivity and continuity
on compact annuli give the stated range of radii.
\end{proof}

The upper bound now yields annular Harnack estimates. These will turn
a zero lower limit into uniform smallness, allowing us to apply
Lemma~\ref{high:smallness}.

\begin{proposition}\label{crit:removable}
If $u$ solves \eqref{eq:main} with $p=p_{\mathrm c}$ and
$\liminf_{\xi\to0}\rho(\xi)^nu(\xi)=0$, then zero is removable.
\end{proposition}

\begin{proof}
The hypothesis means $\liminf_{r\downarrow0}h(r)=0$.
By Proposition~\ref{crit:upper} and \eqref{prelim:annular},
for each $K\Subset\HH\setminus\{0\}$ and all sufficiently small $r$,
\begin{equation}\label{crit:annularharnack}
 0<c_K\leq w_r\leq C_K\quad\text{on }K,\qquad
 \max_{\rho=r} u\leq Hm(r).
\end{equation}
Take any sequence $t_j\downarrow0$ with $h(t_j)\to0$.
By \eqref{crit:annularharnack}, the functions $w_{t_j}$ are uniformly
bounded in a neighborhood of each point $z\ne0$. Thus their limit in
Lemma~\ref{crit:smallminimum} cannot have a pole at any such point.
If the limit is constant, it equals one by \eqref{crit:minconvergence}.
If it is $a\Gamma$, the same normalization gives
\[
 1=\min_{\rho=1}a\Gamma=ac_Q.
\]
Consequently, after passing to a subsequence,
\begin{equation}\label{crit:twolimits}
 w_{t_j}\longrightarrow 1
 \quad\text{or}\quad
 w_{t_j}\longrightarrow\rho^{-2n}
 \qquad\text{in } C^1_{\mathrm{loc}}(\HH\setminus\{0\}).
\end{equation}
In either case the spherical minimum of the limit, multiplied by
$s^n$, is strictly monotone in $s$.

If $\limsup_{r\downarrow0}h(r)>0$, choose $d>0$ below this
upper limit. There are intervals $[a_j,b_j]$ with $b_j\to0$
and points $s_j$ in their interiors such that
\[
 h(a_j),h(b_j)\geq d,\qquad
 h(s_j)=\min_{a_j\leq r\leq b_j}h(r)\longrightarrow0.
\]
To see this, choose $b_j$ with $h(b_j)\geq d$, then a smaller
radius with value below $\min\{d,1/j\}$, and finally a still smaller
$a_j$ with $h(a_j)\geq d$.

By \eqref{crit:annularharnack} on $\{1/2\leq\rho\leq2\}$,
\[
 \sup_{1/2\leq s\leq2}
 \frac{h(s_js)}{h(s_j)}
 =\sup_{1/2\leq s\leq2}s^n\min_{\rho=s}w_{s_j}\leq C .
\]
For large $j$ this gives $h(r)\leq Ch(s_j)<d$ on
$[s_j/2,2s_j]$, whereas $h(a_j),h(b_j)\geq d$.
Since $s_j\in(a_j,b_j)$, the minimizing property of $s_j$ yields
\[
 [s_j/2,2s_j]\subset[a_j,b_j],\qquad
 \frac{h(s_js)}{h(s_j)}\geq1\qquad(1/2\leq s\leq2).
\]
On the other hand, \eqref{crit:twolimits} applied at $s_j$ gives,
after passage to a subsequence,
\[
 \frac{h(s_js)}{h(s_j)}=s^n\min_{\rho=s}w_{s_j}
 \longrightarrow
 \begin{cases}
 s^n &\text{if }w_{s_j}\to1,\\
 s^{-n} &\text{if }w_{s_j}\to\rho^{-2n}.
 \end{cases}
\]
In the first case take $s=1/2$, and in the second take $s=2$.
In either case the limit is $2^{-n}<1$, a contradiction.
Thus $h(r)\to0$.
Consequently,
\begin{equation}\label{crit:uniformsmall}
 \max_{\rho=r} r^n u\leq Hh(r)\longrightarrow0.
\end{equation}
Since $q>p_{\mathrm S}$ and $2/(q-1)=n$, Lemma~\ref{high:smallness}
applies on a sufficiently small punctured ball and gives the extension.
\end{proof}

\begin{proof}[Proof of Theorem~\ref{thm:critical}]
A smooth extension implies $\rho^nu\to0$. Conversely,
Proposition~\ref{crit:removable} gives removability as soon as the
lower limit vanishes. For a nonremovable singularity the lower
limit is therefore strictly positive, and Proposition~\ref{crit:upper}
gives a finite upper limit. Adjusting the constants on a compact
annulus gives \eqref{eq:critical-twosided} for $0<\rho<1/2$.
\end{proof}

We conclude the critical case by transferring the local estimates to
infinity. The entire classification excludes a removable end after
CR inversion.

\begin{proof}[Proof of Corollary~\ref{cor:global-critical}]
The solution $u$ is smooth off zero by interior regularity. Consider
\[
 \iota(z,t)=\left(-\frac{z}{|z|^2-it},
                   -\frac{t}{|z|^4+t^2}\right),\qquad
 (\mathcal Kf)(\xi)=\rho(\xi)^{2-Q}f(\iota(\xi)).
\]
With the present normalization, CR inversion satisfies
\[
 \iota^2=\mathrm{id},\qquad
 \rho(\iota(\xi))=\rho(\xi)^{-1},\qquad
 |\det D\iota(\xi)|=\rho(\xi)^{-2Q},\qquad
 \mathcal K^2=\mathrm{id}.
\]
The local Kelvin covariance formula is
\begin{equation}\label{crit:kelvin-covariance}
 -\Delta_H(\mathcal Kf)
 =\rho^{-Q-2}(-\Delta_Hf)\circ\iota .
\end{equation}
For completeness, this identity requires no finite-energy assumption
on $f$. For $f,\varphi\in C_c^\infty(\HH\setminus\{0\})$,
polarization of the Kelvin energy isometry
\cite[Section~3.2, Proposition~3.1(i)]{PalatucciPiccinini2026},
followed by integration by parts and the change of variables
$\xi=\iota(\eta)$, gives
\begin{align*}
 \int_{\HH}\langle\nabla_H\mathcal Kf,\nabla_H\varphi\rangle\,d\xi
 &=\int_{\HH}\langle\nabla_Hf,\nabla_H\mathcal K\varphi\rangle\,d\xi\\
 &=\int_{\HH}(-\Delta_Hf)(\xi)\rho(\xi)^{2-Q}
                   \varphi(\iota(\xi))\,d\xi\\
 &=\int_{\HH}\rho(\eta)^{-Q-2}(-\Delta_Hf)(\iota(\eta))
                   \varphi(\eta)\,d\eta .
\end{align*}
Thus \eqref{crit:kelvin-covariance} holds distributionally, and hence
pointwise, for compactly supported smooth functions. A cutoff equal
to one near the inverse image of any fixed point extends it to every
smooth function on $\HH\setminus\{0\}$, by locality.

Set $v=\mathcal Ku$. Since $(Q-2)p_{\mathrm c}=Q+2$,
\eqref{crit:kelvin-covariance} shows that
\[
 -\Delta_Hv=v^{p_{\mathrm c}},\qquad v>0
 \quad\text{in }\HH\setminus\{0\}.
\]
The origin is nonremovable for $u$, so Theorem~\ref{thm:critical}
gives constants $c_0,C_0>0$ such that
\[
 c_0\rho(\xi)^{-n}\leq u(\xi)\leq C_0\rho(\xi)^{-n}
 \qquad(0<\rho(\xi)<1/2).
\]
Consequently,
\begin{equation}\label{crit:kelvin-tail-bounds}
 c_0\rho(\eta)^{-n}\leq v(\eta)\leq C_0\rho(\eta)^{-n}
 \qquad(\rho(\eta)>2).
\end{equation}

Suppose that the origin is removable for $v$. Its positive smooth
extension is bounded on compact sets and, by
\eqref{crit:kelvin-tail-bounds}, also at infinity. The classification
of bounded positive entire solutions
\cite{CLMR2023,Li2026,LiLiuMa2026} therefore identifies $v$ as a
Jerison--Lee bubble. The explicit bubble formula and
$\rho(a^{-1}\circ\eta)\geq\rho(\eta)-\rho(a)$ for a fixed center
$a$ give
\[
 v(\eta)=O(\rho(\eta)^{-2n})\qquad(\rho(\eta)\to\infty).
\]
Since $n>0$, this contradicts the lower bound in
\eqref{crit:kelvin-tail-bounds}. Thus the origin is nonremovable for $v$.
Applying Theorem~\ref{thm:critical} to $v$ yields constants
$c_1,C_1>0$ such that
\[
 c_1\rho(\eta)^{-n}\leq v(\eta)\leq C_1\rho(\eta)^{-n}
 \qquad(0<\rho(\eta)<1/2).
\]
Using $u=\mathcal Kv$ and $\rho\circ\iota=\rho^{-1}$ gives
\[
 c_1\rho(\xi)^{-n}\leq u(\xi)\leq C_1\rho(\xi)^{-n}
 \qquad(\rho(\xi)>2).
\]
Finally, the positive continuous function $\rho^nu$ has a positive
minimum and a finite maximum on the compact annulus
$\{1/2\leq\rho\leq2\}$. Combining these extrema with the bounds
near zero and infinity proves \eqref{eq:global-critical-bounds}.
\end{proof}

\section{The subcritical cases}\label{subcrit:section}

In this section, we prove the three parts of Theorem~\ref{thm:subcritical} in the
order determined by the Serrin exponent.

\subsection{The sub-Serrin case}\label{low:section}

For $1<p<p_{\mathrm S}$, we have $\Gamma^p\in L^1_{\mathrm{loc}}(\HH)$.
The mean formula gives $u\leq C\Gamma$, and the potential of $u^p$
is then of lower order than $\Gamma$. This identifies the leading
fundamental-solution term; when its coefficient vanishes, iteration
of the potential estimate gives removability.

\begin{proof}[Proof of Theorem~\ref{thm:subcritical}(1)]
Write $\gamma=Q-2$ and let $a$ be the mass in \eqref{low:riesz}.
By \eqref{low:mean-leading},
\[
 r^\gamma M(r)\longrightarrow \frac{a}{\gamma\kappa}
 \qquad(r\downarrow0).
\]
Although the exponent $\alpha=2/(p-1)$ in the upper estimate of
Ma and Ou \cite[Theorem~1.2]{MaOu2023} exceeds $\gamma$, this
estimate yields the uniform comparison \eqref{prelim:annular}.
Applying the comparison on $\Sigma$ gives
\[
 \max_{\rho=r}u\leq H\min_{\rho=r}u\leq HM(r).
\]
Multiplying by $r^\gamma$ and using the limit of $r^\gamma M(r)$
gives
\[
 \limsup_{r\downarrow0} r^\gamma\max_{\rho=r}u
 \leq \frac{Ha}{\gamma\kappa}<\infty .
\]
We have thus improved the upper bound to
\begin{equation}\label{low:fundamental-upper}
 u(\xi)\leq C\rho(\xi)^{-\gamma}
 \qquad(0<\rho(\xi)<R)
\end{equation}
for some $R\in(0,1)$.

To estimate \eqref{low:local-representation}, note that $\gamma\geq2$
and $1<p<Q/\gamma$ give
\[
 2<\gamma p<Q.
\]
Consequently \eqref{low:power-potential} gives, with $r=\rho(\xi)$,
\[
 0\leq\mathcal N_R(u^p)(\xi)
 \leq C\int_{\HH}\Gamma(\eta^{-1}\circ\xi)\rho(\eta)^{-\gamma p}\,d\eta
 \leq C r^{2-\gamma p}.
\]
Using $\Gamma(\xi)=c_Qr^{-\gamma}$ in
\eqref{low:local-representation}, we therefore have
\[
 \frac{u(\xi)}{\Gamma(\xi)}-a
 =c_Q^{-1}r^\gamma\bigl(\mathcal N_R(u^p)(\xi)+H_R(\xi)\bigr).
\]
Since $H_R$ is bounded and $\gamma+2=Q$, it follows that
\[
 \left|\frac{u(\xi)}{\Gamma(\xi)}-a\right|
 \leq C\bigl(r^{Q-\gamma p}+r^\gamma\bigr)
 \longrightarrow0 .
\]
The estimate is independent of the angular variable. This proves
\eqref{eq:weak-asymptotic} if $a>0$, in which case the singularity
is nonremovable.

If $a=0$, we iterate the potential estimate. Suppose that for some
$0<\beta\leq\gamma$ and $0<R<1$,
\[
 u(\xi)\leq C\rho(\xi)^{-\beta}\qquad (0<\rho(\xi)<R).
\]
If $p\beta>2$, then $2<p\beta\leq p\gamma<Q$. Using
\eqref{low:local-representation} with $a=0$, followed by
\eqref{low:power-potential}, gives
\[
 u(\xi)\leq \|H_R\|_{L^\infty(B_R)} + C\int_{B_R}\Gamma(\eta^{-1}\circ\xi)\rho(\eta)^{-p\beta}\,d\eta \leq C\bigl(1+\rho(\xi)^{2-p\beta}\bigr) \leq C'\rho(\xi)^{-(p\beta-2)} .
\]
Starting with $\beta_0=\gamma$ in \eqref{low:fundamental-upper},
set $\beta_{k+1}=p\beta_k-2$
as long as $p\beta_k>2$. At each such step,
\[
 \beta_k-\beta_{k+1}=2-(p-1)\beta_k
 \geq2-(p-1)\gamma>0 .
\]
The last inequality follows from $p<Q/(Q-2)$. In particular,
the exponents decrease by a fixed positive amount as long as the
iteration continues. After finitely many steps we reach an
exponent $\beta>0$ with $p\beta\leq2$.

If $p\beta<2$, choose $Q/2<s<Q/(p\beta)$. Then $u^p\in L^s(B_R)$,
so \eqref{prelim:boundedpotential} bounds $\mathcal N_R(u^p)$.
If $p\beta=2$, choose $0<\delta<\min\{Q-2,2/p\}$. Since $R<1$,
\[
 u^p\leq C\rho^{-2}\leq C\rho^{-2-\delta}
 \qquad\text{in } B_R\setminus\{0\}.
\]
We have $2<2+\delta<Q$, so another application of
\eqref{low:power-potential} gives $u\leq C\rho^{-\delta}$.
Now $p\delta<2$, and the preceding argument applies.
In either case $u=H_R+\mathcal N_R(u^p)$ is bounded near zero.
The observation following Lemma~\ref{crit:extension} completes
the proof of removability.
\end{proof}

\subsection{The Serrin case}\label{serrin:section}\label{low:proof-serrin}
At $p=p_{\mathrm S}$, we have $2/(p-1)=\gamma=Q-2$.
We determine the logarithmic correction by comparing the weighted
mean $M(r)$ and the mass $F(r)$ from \eqref{low:mean-integral}.
Their evolution yields an ordinary differential system, while a
harmonic-limit argument makes the leading term uniform on gauge
spheres. The weighted and unweighted angular integrals then determine
the coefficient in Theorem~\ref{thm:subcritical}(2). With $t=-\log r$, the functions $x(t)=r^\gamma M(r)$ and
$y(t)=F(r)/\kappa$ will satisfy the system in the next lemma.

\begin{lemma}\label{low:ode-dichotomy}
Let $\gamma>0$, $p>1$, and let $x,y$ be positive $C^1$ functions on
$[T,\infty)$ tending to zero. Suppose
\[
 x'=-\gamma x+y,\qquad y'=-A(t)x^p,
 \qquad 0<c\leq A(t)\leq C<\infty.
\]
Exactly one of the following alternatives holds.
\begin{enumerate}
\item We have $y/x\to0$, and $e^{\gamma t}x(t)$ tends to a finite positive limit.
\item We have $y/x\to\gamma$, and $x(t+s)/x(t)\to1$ uniformly for $s$ in
      each fixed compact interval.
\end{enumerate}
\end{lemma}

\begin{proof}
Since $x$ and $y$ are positive, the function
\(
R(t):={y(t)}/{x(t)}
\)
is positive and belongs to $C^1([T,\infty))$.
The equations give
\begin{equation}\label{low:ratio-equation}
R' =\frac{y'x-yx'}{x^2} =\frac{-A(t)x^{p+1}-y(-\gamma x+y)}{x^2} =\gamma R-R^2-A(t)x^{p-1}.
\end{equation}
In particular,
\[
R'\leq\gamma R-R^2.
\]
Dividing by $R^2$ gives
\[
\left(\frac1R\right)'
=-\frac{R'}{R^2}\geq1-\frac\gamma R.
\]
After multiplication by $e^{\gamma t}$ and integration from
$T$ to $t$, this yields
\[
\frac1{R(t)}
\geq\frac1\gamma+
\left(\frac1{R(T)}-\frac1\gamma\right)
e^{-\gamma(t-T)}.
\]
Since the right side tends to $1/\gamma>0$, it follows that
\[
 \limsup_{t\to\infty} R(t)\leq\gamma.
\]
We next show that $R$ tends either to zero or to $\gamma$.
Fix $\varepsilon\in(0,\gamma/2)$.
Since $x(t)\to0$ and $A(t)\leq C$, there exists
$T_\varepsilon\geq T$ such that
\[
A(t)x(t)^{p-1}
\leq\frac12\varepsilon(\gamma-\varepsilon)
\qquad(t\geq T_\varepsilon).
\]
For $\varepsilon\leq R\leq\gamma-\varepsilon$, we have
\[
R(\gamma-R)\geq\varepsilon(\gamma-\varepsilon).
\]
Thus \eqref{low:ratio-equation} implies
\[
R'(t)\geq\frac12\varepsilon(\gamma-\varepsilon)
=:d_\varepsilon>0
\]
whenever $t\geq T_\varepsilon$ and
$\varepsilon\leq R(t)\leq\gamma-\varepsilon$.
In particular, at either level $R=\varepsilon$ or
$R=\gamma-\varepsilon$, the derivative is strictly positive.
The function $R$ therefore cannot cross either level downwards
after $T_\varepsilon$.
Indeed, a first crossing from above to below such a level
would require a nonpositive derivative at the crossing time,
contrary to the preceding inequality.

Let
\[
L:=\limsup_{t\to\infty}R(t)\in[0,\gamma].
\]
If $L=0$, positivity gives $R(t)\to0$.
Suppose $L>0$, and choose any
\[
0<\varepsilon<\min\{L,\gamma/2\}.
\]
By the definition of $L$, there exists
$t_0\geq T_\varepsilon$ such that $R(t_0)>\varepsilon$.
If $R(t_0)\geq\gamma-\varepsilon$, the impossibility of
downward crossing gives
\[
R(t)\geq\gamma-\varepsilon\qquad(t\geq t_0).
\]
If instead
$\varepsilon<R(t_0)<\gamma-\varepsilon$, the function cannot
return to or below $\varepsilon$.
As long as it has not reached $\gamma-\varepsilon$, we have
$R'\geq d_\varepsilon$, and hence
\[
R(t)\geq R(t_0)+d_\varepsilon(t-t_0).
\]
It must therefore reach $\gamma-\varepsilon$ in finite time.
After it reaches that level, it cannot cross downwards.
In either case,
\[
\liminf_{t\to\infty}R(t)\geq\gamma-\varepsilon.
\]
Since $\varepsilon$ can be arbitrarily small, we obtain
$\liminf R\geq\gamma$.
Together with $\limsup R\leq\gamma$, this proves
$R(t)\to\gamma$.

Suppose first that $R(t)\to\gamma$.
The equation for $x$ gives
\[
(\log x)'=\frac{x'}x=-\gamma+R\longrightarrow0.
\]
Let $I\subset\mathbb R$ be a fixed compact interval, and choose
$S>0$ such that $I\subset[-S,S]$.
For $t\geq T+S$ and $s\in I$, we have
\[
\left|\log\frac{x(t+s)}{x(t)}\right| =\left|\int_t^{t+s}(-\gamma+R(\tau))\,d\tau\right| \leq S\sup_{t-S\leq\tau\leq t+S}|R(\tau)-\gamma| \longrightarrow0.
\]
The upper bound is independent of $s\in I$.
Taking exponentials therefore proves
\[
\frac{x(t+s)}{x(t)}\longrightarrow1
\quad\text{uniformly for }s\in I.
\]
Suppose now that $R(t)\to0$. Choose $\gamma/p<\beta<\gamma$.
For sufficiently large $t$,
\[
 \frac{x'(t)}{x(t)}=-\gamma+R(t)\leq-\beta.
\]
Integrating from a sufficiently large $T_0$ to $t$ gives
\[
 x(t)\leq x(T_0)e^{-\beta(t-T_0)}=C_\beta e^{-\beta t}.
\]
Since $y(t)\to0$, we can integrate the second equation from $t$
to infinity and obtain
\[
 0<y(t)=\int_t^\infty A(s)x(s)^p\,ds
 \leq C C_\beta^p\int_t^\infty e^{-p\beta s}\,ds
 =\frac{C C_\beta^p}{p\beta}e^{-p\beta t}.
\]
The choice $\beta>\gamma/p$ ensures that $p\beta-\gamma>0$.
Thus $e^{\gamma t}y(t)$ is integrable at infinity.
The first equation now yields
\[
 e^{\gamma t}x(t)=e^{\gamma T}x(T)+
 \int_T^t e^{\gamma s}y(s)\,ds
 \longrightarrow e^{\gamma T}x(T)+
 \int_T^\infty e^{\gamma s}y(s)\,ds\in(0,\infty).
\]
This proves the first alternative.
\end{proof}

We return to a positive solution $u$ of \eqref{eq:main} with
$p=p_{\mathrm S}=1+1/n$.
For $0<r<1$, put $t:=-\log r$, so that $r=e^{-t}$ and $dr/dt=-r$,
and define
\begin{equation}\label{low:serrin-variables}
x(t):=r^\gamma M(r),\qquad
y(t):=\frac{F(r)}\kappa,\qquad
A(t):=\frac1\kappa\int_\Sigma
\left(\frac{u(\delta_r\omega)}{M(r)}\right)^p d\mu(\omega).
\end{equation}
The flux identity for $M$ and the polar formula for $F$ yield
the system in Lemma~\ref{low:ode-dichotomy}; annular comparison
provides the bounds for $A(t)$.

\begin{lemma}\label{low:serrin-reduction}
Under the above assumptions and notation, for each
$K\Subset\mathbb H^n\setminus\{0\}$, there exist
constants $c_K,C_K>0$ such that
\[
c_K\leq\frac{u(\delta_r\xi)}{M(r)}\leq C_K
\quad\text{for }\xi\in K
\]
and all sufficiently small $r>0$.
Moreover, the functions $x,y,A$ satisfy the assumptions
of Lemma~\ref{low:ode-dichotomy}.
If $y(t)/x(t)\to0$ as $t\to\infty$,
then the origin is removable.
\end{lemma}

\begin{proof}
Since $p=p_{\mathrm S}$, we have
\[
\gamma=Q-2=2n,\qquad
\gamma(p-1)=2,\qquad \gamma p=Q.
\]
By Lemma~\ref{crit:extension}, the coefficient $a$ in
\eqref{low:riesz} is zero. Thus
\[
-\Delta_Hu=u^p
\quad\text{in distributions across the origin}.
\]
Since $p_{\mathrm S}<p_{\mathrm c}$, the subcritical estimate of Ma and Ou \cite[Theorem~1.2]{MaOu2023}
applies and gives
\begin{equation}\label{low:serrin-initial-bound}
u(\xi)\leq C\rho(\xi)^{-2/(p-1)}
=C\rho(\xi)^{-\gamma}
\quad\text{near zero}.
\end{equation}
Thus \eqref{prelim:annular} applies with $\alpha=\gamma$.
Since the measure $\psi\,d\mu/\kappa$ has total mass one, we have
\[
 \min_{\rho=r}u\leq M(r)\leq\max_{\rho=r}u.
\]
In particular, for some $H\geq1$ independent of small $r$,
\begin{equation}\label{low:serrin-harnack}
 H^{-1}M(r)\leq u(\delta_r\omega)\leq HM(r)
 \qquad(\omega\in\Sigma).
\end{equation}
More generally, let $K\Subset\HH\setminus\{0\}$ and put
$m(r)=\min_{\rho=r}u$. Applying \eqref{prelim:annular} on $K\cup\Sigma$
gives, for all sufficiently small $r$,
\[
 c_K m(r)\leq u(\delta_r\xi)\leq C_K m(r)
 \quad(\xi\in K),\qquad m(r)\leq M(r)\leq C_K m(r).
\]
It follows that $c_K/C_K\leq u(\delta_r\xi)/M(r)\leq C_K$ on $K$.

Because $a=0$, \eqref{low:mean-leading} gives
$r^\gamma M(r)\to0$ as $r\to0$.
Combining this with \eqref{low:serrin-harnack} gives
\begin{equation}\label{low:serrin-vanishing}
r^\gamma M(r)\longrightarrow0,
\qquad
\sup_{\rho=r}r^\gamma u\longrightarrow0.
\end{equation}
By the chain rule,
\[
x'(t) =-r\frac{d}{dr}\bigl(r^\gamma M(r)\bigr) =-\gamma r^\gamma M(r)-r^{\gamma+1}M'(r).
\]
Since $\gamma+1=Q-1$ and $a=0$, the flux identity
\eqref{low:mean-flux} gives
\[
-r^{\gamma+1}M'(r)
=\frac{F(r)}\kappa=y(t).
\]
Consequently, $x'=-\gamma x+y$.

The polar integration formula gives
\[
F(r)=\int_0^r s^{Q-1}
\int_\Sigma u(\delta_s\omega)^p\,d\mu(\omega)\,ds,
\]
and therefore
\[
F'(r)=r^{Q-1}\int_\Sigma
u(\delta_r\omega)^p\,d\mu(\omega).
\]
It follows that
\[
y'(t) =-\frac r\kappa F'(r) =-\frac{r^Q}{\kappa}\int_\Sigma u(\delta_r\omega)^p\,d\mu(\omega) =-r^QM(r)^pA(t).
\]
Using $\gamma p=Q$, we have
$r^QM(r)^p=(r^\gamma M(r))^p=x(t)^p$.
Hence the exact system is
\begin{equation}\label{low:serrin-system}
x'=-\gamma x+y,\qquad y'=-A(t)x^p.
\end{equation}
The functions $x$ and $y$ are positive and $C^1$ for all
sufficiently large $t$.
By \eqref{low:serrin-vanishing}, $x(t)\to0$.
Also, $u^p\in L^1$ near zero implies $F(r)\to0$ as
$r\to0$, and hence $y(t)\to0$.
Finally, \eqref{low:serrin-harnack} gives the explicit bounds
\[
\frac{\sigma}{\kappa}H^{-p}
\leq A(t)\leq\frac{\sigma}{\kappa}H^p.
\]
All hypotheses of Lemma~\ref{low:ode-dichotomy} are therefore
satisfied.

In the case $y(t)/x(t)\to0$, Lemma~\ref{low:ode-dichotomy} gives
\[
 M(r)=e^{\gamma t}x(t)\longrightarrow L\in(0,\infty).
\]
Thus $u$ is bounded by \eqref{low:serrin-harnack}. The observation
following Lemma~\ref{crit:extension} gives removability.
\end{proof}

For the remaining case $y/x\to\gamma$, we adapt the argument of \cite[Lemma~3.1]{XuYangSerrin2026},
normalizing by the weighted spherical mean.

\begin{lemma}\label{low:serrin-normalized-limit}
Under the assumptions and notation of
Lemma~\ref{low:serrin-reduction}, suppose that the second alternative of
Lemma~\ref{low:ode-dichotomy} holds. Then
\begin{equation}\label{low:serrin-profile}
 \frac{u\circ\delta_r}{M(r)}
 \longrightarrow \rho^{-\gamma}\quad\text{in }
 C^\infty_{\mathrm{loc}}(\HH\setminus\{0\})\qquad (r\downarrow0).
\end{equation}
In particular,
\begin{equation}\label{low:serrin-angular-flattening}
\sup_{\omega\in\Sigma}
\left|\frac{u(\delta_r\omega)}{M(r)}-1\right|
\longrightarrow0\qquad\text{as }r\downarrow0.
\end{equation}
Moreover,
\begin{equation}\label{low:serrin-A-limit}
A(t)\longrightarrow\frac{\sigma}{\kappa}
\qquad\text{as }t\to\infty.
\end{equation}
\end{lemma}

\begin{proof}
For $s>0$, the radius $rs$ corresponds to the new variable
$t-\log s$. Consequently,
\[
\frac{M(rs)}{M(r)} =\frac{(rs)^{-\gamma}x(t-\log s)} {r^{-\gamma}x(t)} =s^{-\gamma}\frac{x(t-\log s)}{x(t)}.
\]
If $s$ ranges over a fixed compact subset of $(0,\infty)$,
then $-\log s$ ranges over a bounded interval.
The uniform convergence for bounded shifts in
Lemma~\ref{low:ode-dichotomy} therefore gives
\begin{equation}\label{low:serrin-slow-mean}
\frac{M(rs)}{M(r)}\longrightarrow s^{-\gamma}
\quad\text{uniformly for }s\text{ in compact subsets of }(0,\infty).
\end{equation}
Let $r_j\to0$ be an arbitrary sequence, and put
\[
t_j:=-\log r_j,\qquad
W_j(\xi):=\frac{u(\delta_{r_j}\xi)}{M(r_j)}.
\]
By the homogeneity of the sub-Laplacian,
\[
-\Delta_HW_j =r_j^2M(r_j)^{p-1}W_j^p =\bigl(r_j^\gamma M(r_j)\bigr)^{p-1}W_j^p =x(t_j)^{p-1}W_j^p
\]
in $B_{1/r_j}\setminus\{0\}$, where we used
$\gamma(p-1)=2$.
The Harnack bounds established above give
\[
0<c_K\leq W_j\leq C_K
\quad\text{on each }K\Subset\mathbb H^n\setminus\{0\}
\]
for all sufficiently large $j$.
The rescaled source satisfies
\[
 \sup_K x(t_j)^{p-1}W_j^p
 \leq C_K^p x(t_j)^{p-1}\longrightarrow0
\]
by \eqref{low:serrin-vanishing}. For each integer $k\geq2$,
the annulus $\{1/k<\rho<k\}$ is contained in the domain of $W_j$
for all sufficiently large $j$. Applying Lemma~\ref{prelim:compactness}
on these annuli and using a diagonal argument, we may pass to a
subsequence such that
\[
W_j\longrightarrow W
\quad\text{in }C^\infty_{\mathrm{loc}}
(\mathbb H^n\setminus\{0\}),
\]
where
\[
W>0,\qquad -\Delta_HW=0
\quad\text{in }\mathbb H^n\setminus\{0\}.
\]
For each fixed $s>0$, convergence on $\partial B_s$
and \eqref{low:serrin-slow-mean} give
\[
\frac1\kappa\int_\Sigma\psi(\omega)W(\delta_s\omega)\,d\mu(\omega) =\lim_{j\to\infty}\frac1\kappa \int_\Sigma\psi(\omega)W_j(\delta_s\omega)\,d\mu(\omega) =\lim_{j\to\infty}\frac{M(r_js)}{M(r_j)} =s^{-\gamma}.
\]

By B\^ocher's theorem \cite[Theorem~1.9]{BLT2014},
$W=b\Gamma+h$ with $b\geq0$ and $h$ harmonic on $\HH$.
For $\rho(\xi)\geq1$, we have
\[
 h(\xi)=W(\xi)-b\Gamma(\xi)\geq-bc_Q\rho(\xi)^{-\gamma}\geq-bc_Q.
\]
Since $h$ is smooth on $\overline{B_1}$, it is bounded below on
the whole group. Applying the Liouville theorem
\cite[Theorem~5.8.1]{BLU2007} to $h-\inf_{\HH}h$ shows that $h$
is constant. This constant is nonnegative since $W>0$ and
$\Gamma(\xi)\to0$ as $\rho(\xi)\to\infty$. Hence
\[
 W(\xi)=A_0+B_0\rho(\xi)^{-\gamma},
 \qquad A_0,B_0\geq0.
\]
Comparing its weighted mean $A_0+B_0s^{-\gamma}$ with the mean
computed above gives
\[
A_0+B_0s^{-\gamma}=s^{-\gamma}
\quad\text{for every }s>0.
\]
Letting $s\to\infty$ gives $A_0=0$, and then setting $s=1$
gives $B_0=1$.
Hence every subsequential limit obtained in this way is
\(
W(\xi)=\rho(\xi)^{-\gamma}.
\)
To prove \eqref{low:serrin-profile} for the full family, suppose
that the convergence fails for some derivative of order at most
$m$ on a compact annulus $K$. Then there exist $\varepsilon_0>0$
and $r_j\downarrow0$ such that
\[
 \left\|\frac{u\circ\delta_{r_j}}{M(r_j)}-\rho^{-\gamma}
 \right\|_{C^m(K)}\geq\varepsilon_0
 \qquad\text{for every }j.
\]
The preceding argument gives a subsequence converging to
$\rho^{-\gamma}$ in $C^m(K)$, a contradiction.
Restricting \eqref{low:serrin-profile} to $\Sigma$, where
$\rho^{-\gamma}=1$, proves \eqref{low:serrin-angular-flattening}.

The quotient $u(\delta_r\omega)/M(r)$ lies in $[H^{-1},H]$ by
\eqref{low:serrin-harnack}.
Since $s\mapsto s^p$ has bounded derivative on this interval,
\[
\sup_{\omega\in\Sigma}
\left|\left(\frac{u(\delta_r\omega)}{M(r)}\right)^p-1\right|
\longrightarrow0.
\]
Consequently,
\[
\left|A(t)-\frac\sigma\kappa\right|
\leq\frac\sigma\kappa
\sup_{\omega\in\Sigma}
\left|\left(\frac{u(\delta_r\omega)}{M(r)}\right)^p-1\right|
\longrightarrow0
\quad\text{as }t=-\log r\to\infty.
\]
This proves \eqref{low:serrin-A-limit}.
\end{proof}

We now compute $\kappa/\sigma$ in polar coordinates to identify
the constant $K_n$ in \eqref{eq:Kn}.

\begin{lemma}\label{low:serrin-geometric-constant}
Let $\sigma$ and $\kappa$ be defined by
\eqref{low:angular-constants}. Then
\begin{equation}\label{low:serrin-constant-explicit}
\frac{\kappa}{\sigma}
=\frac{\displaystyle\int_0^\pi\sin^n\theta\,d\theta}
{\displaystyle\int_0^\pi\sin^{n-1}\theta\,d\theta},
\qquad
K_n=\left(2n^2\frac{\kappa}{\sigma}\right)^n
=\left(
2n^2\frac{\displaystyle\int_0^\pi\sin^n\theta\,d\theta}
{\displaystyle\int_0^\pi\sin^{n-1}\theta\,d\theta}
\right)^n.
\end{equation}
In particular, $K_1=4/\pi$.
\end{lemma}

\begin{proof}
Write $(z,\tau)\in\mathbb C^n\times\mathbb R$, using $\tau$ for the
central coordinate to distinguish it from $t=-\log r$. Put
\[
z=\ell\zeta,
\qquad \ell=|z|>0,
\qquad \zeta\in\mathbb S^{2n-1},
\]
and let $dS_\zeta$ be the Euclidean surface measure on
$\mathbb S^{2n-1}\subset\mathbb R^{2n}$.
Ordinary polar coordinates in the $z$ variables give
\[
d\xi=dz\,d\tau
=\ell^{2n-1}\,d\ell\,d\tau\,dS_\zeta.
\]
With $s:=\ell^2$, we have
\[
ds=2\ell\,d\ell,
\qquad
\ell^{2n-1}\,d\ell=\frac12s^{n-1}\,ds,
\]
and hence
\[
d\xi=\frac12s^{n-1}\,ds\,d\tau\,dS_\zeta.
\]
Now use
\[
s=r^2\sin\theta,
\qquad \tau=r^2\cos\theta,
\qquad r>0,\quad 0<\theta<\pi.
\]
These coordinates satisfy
\[
\rho(z,\tau)^4=|z|^4+\tau^2=s^2+\tau^2=r^4,
\]
so $r=\rho(z,\tau)$.
The absolute value of the Jacobian is
\[
\left|\frac{\partial(s,\tau)}{\partial(r,\theta)}\right|
=\left|\det\begin{pmatrix}
 2r\sin\theta & r^2\cos\theta\\
 2r\cos\theta & -r^2\sin\theta
\end{pmatrix}\right|=2r^3.
\]
Substitution gives
\[
d\xi =\tfrac12(r^2\sin\theta)^{n-1}\,2r^3\,dr\,d\theta\,dS_\zeta
=r^{Q-1}\sin^{n-1}\theta\,dr\,d\theta\,dS_\zeta.
\]
The corresponding point on the unit gauge sphere is
\[
\omega(\theta,\zeta)
=\bigl(\sqrt{\sin\theta}\,\zeta,\cos\theta\bigr),
\]
and $(z,\tau)=\delta_r\omega(\theta,\zeta)$.
Comparison with \eqref{low:polar} gives
\[
d\mu=\sin^{n-1}\theta\,d\theta\,dS_\zeta.
\]
The two points of $\Sigma$ with $z=0$ correspond to
$\theta=0,\pi$ and have zero $d\mu$ measure, so omitting them
does not change the angular integrals.
Moreover,
\[
\psi(\omega(\theta,\zeta))
=\left|\sqrt{\sin\theta}\,\zeta\right|^2
=\sin\theta.
\]
It follows that
\[
\sigma =|\mathbb S^{2n-1}| \int_0^\pi\sin^{n-1}\theta\,d\theta, \qquad \kappa =|\mathbb S^{2n-1}| \int_0^\pi\sin^n\theta\,d\theta.
\]
Cancelling the common factor $|\mathbb S^{2n-1}|$
yields \eqref{low:serrin-constant-explicit}.
For $n=1$, the two integrals are
\[
\int_0^\pi\sin\theta\,d\theta=2,
\qquad
\int_0^\pi1\,d\theta=\pi,
\]
so $K_1=4/\pi$.
\end{proof}

The ratio arises because the flux identity \eqref{low:mean-flux}
uses $\psi\,d\mu$, of mass $\kappa$, whereas $F'$ uses $d\mu$,
of mass $\sigma$.

\begin{proof}[Proof of Theorem~\ref{thm:subcritical}(2)]
By Lemma~\ref{low:serrin-reduction}, Lemma~\ref{low:ode-dichotomy}
applies, and its first alternative gives removability. In the second,
$y(t)/x(t)\to\gamma$.
Since $y'=-A(t)x^p$, differentiation gives
\[
\frac{d}{dt}\bigl(y(t)^{1-p}\bigr) =(1-p)y(t)^{-p}y'(t) =(p-1)A(t)\left(\frac{x(t)}{y(t)}\right)^p.
\]
By \eqref{low:serrin-A-limit} and $x(t)/y(t)\to\gamma^{-1}$,
\[
\frac{d}{dt}\bigl(y(t)^{1-p}\bigr)\longrightarrow
L:=(p-1)\frac{\sigma}{\kappa}\gamma^{-p}>0.
\]
Fix $0<\varepsilon<L$. For all sufficiently large $T_\varepsilon$
we have
\[
 L-\varepsilon\leq \frac{d}{dt}\bigl(y(t)^{1-p}\bigr)
 \leq L+\varepsilon\qquad(t\geq T_\varepsilon).
\]
Integration from $T_\varepsilon$ to $t>T_\varepsilon$ gives
\[
 L-\varepsilon
 \leq\frac{y(t)^{1-p}-y(T_\varepsilon)^{1-p}}{t-T_\varepsilon}
 \leq L+\varepsilon .
\]
Letting $t\to\infty$ and then $\varepsilon\downarrow0$, we obtain
\[
 \frac{y(t)^{1-p}}{t}\longrightarrow L.
\]
Since $p>1$ and $L>0$, this is equivalent to
\[
y(t)\sim L^{-1/(p-1)}t^{-1/(p-1)}.
\]
Multiplying by $x(t)/y(t)\to\gamma^{-1}$, we find
\[
x(t)\sim\gamma^{-1}L^{-1/(p-1)}t^{-1/(p-1)}.
\]
The coefficient satisfies
\[
\begin{aligned}
\gamma^{-1}L^{-1/(p-1)}
&=\gamma^{-1}
\left(\frac{\kappa\gamma^p}{(p-1)\sigma}\right)^{1/(p-1)}\\
&=\gamma^{p/(p-1)-1}
\left(\frac{\kappa}{(p-1)\sigma}\right)^{1/(p-1)}
=\left(\frac{\gamma\kappa}{(p-1)\sigma}\right)^{1/(p-1)}.
\end{aligned}
\]
Consequently,
\begin{equation}\label{low:serrin-mean-asymptotic}
x(t)\sim
\left(\frac{\gamma\kappa}{(p-1)\sigma}\right)^{1/(p-1)}
t^{-1/(p-1)}.
\end{equation}
Recall that $\gamma=2n$ and $p-1=1/n$.
Thus \eqref{low:serrin-mean-asymptotic} becomes
\[
t^nx(t)\longrightarrow
K_n=\left(2n^2\frac{\kappa}{\sigma}\right)^n.
\]
For $r=e^{-t}$ and $\omega\in\Sigma$, the definition of $x$ gives
\[
r^{2n}\left(\log\frac1r\right)^nu(\delta_r\omega)
=t^nx(t)\frac{u(\delta_r\omega)}{M(r)}.
\]
Using \eqref{low:serrin-angular-flattening}, we obtain
\[
\sup_{\omega\in\Sigma} \left|r^{2n}\left(\log\frac1r\right)^nu(\delta_r\omega)-K_n\right| \leq t^nx(t)\sup_{\omega\in\Sigma} \left|\frac{u(\delta_r\omega)}{M(r)}-1\right| +\left|t^nx(t)-K_n\right| \longrightarrow0.
\]
Here $t^nx(t)$ is bounded for large $t$, since it converges to $K_n$.
We have therefore proved
\begin{equation}\label{low:serrin-final}
\lim_{\xi\to0}\rho(\xi)^{2n}
\left(\log\frac1{\rho(\xi)}\right)^nu(\xi)
=K_n,
\qquad
K_n=\left(2n^2\frac{\kappa}{\sigma}\right)^n,
\end{equation}
with convergence uniform in the angular variables.
By Lemma~\ref{low:serrin-geometric-constant}, this is precisely
the constant in \eqref{eq:Kn}.

Finally, \eqref{low:serrin-final} and $K_n>0$ give
$u(\delta_r\omega)\sim K_nr^{-\gamma}(\log(1/r))^{-n}$ uniformly
in $\omega$, and
\[
r^{-\gamma}\left(\log\frac1r\right)^{-n}
=e^{\gamma t}t^{-n}\longrightarrow\infty
\qquad(t=-\log r\to\infty).
\]
Thus the second alternative is nonremovable, completing
part~(2) of Theorem~\ref{thm:subcritical}.
\end{proof}

\subsection{The super-Serrin subcritical case}\label{high:section}

We prove part~(3) by a first-crossing rescaling: failure of uniform
smallness produces a nonzero entire solution, contradicting the
Liouville theorem of Ma and Ou \cite{MaOu2023}. Assume throughout this subsection that
\[
 p_{\mathrm S}<p<p_{\mathrm c},\qquad
 \alpha=\frac{2}{p-1},\qquad n<\alpha<Q-2 .
\]
The estimate in \cite[Theorem~1.2]{MaOu2023} gives
\begin{equation}\label{high:MO-upper}
 u(\xi)\leq C_0\rho(\xi)^{-\alpha}\qquad (0<\rho(\xi)<1/2)
\end{equation}
after increasing the constant on a compact annulus. The point is to
prove that smallness along one sequence of radii implies the uniform
bound required in Lemma~\ref{high:smallness}.

\begin{proof}[Proof of Theorem~\ref{thm:subcritical}(3)]
Suppose that $\liminf_{\xi\to0}\rho(\xi)^\alpha u(\xi)=0$.
Set
\[
 D(r)=\max_{\rho(\xi)=r}r^\alpha u(\xi),\qquad 0<r<1/2.
\]
Choose $\xi_j\to0$ with $\rho(\xi_j)^\alpha u(\xi_j)\to0$.
Passing to a subsequence, we may assume that
$r_j=\rho(\xi_j)\downarrow0$. By \eqref{high:MO-upper} we may
apply \eqref{prelim:annular} on $\Sigma$ to obtain
\[
 D(r_j)\leq C r_j^\alpha\min_{\rho=r_j}u
 \leq C r_j^\alpha u(\xi_j)\longrightarrow0.
\]
We claim that $D(r)\to0$ as $r\downarrow0$, using a first-crossing
rescaling if this fails.

We use the choice of radii in the proof of
\cite[Proposition~3.2]{XuYang2026}. That argument uses
only continuity of the scaled maximum and uniform Harnack estimates
on fixed annuli. The first holds by compactness of $\Sigma$, and the
second follows from \eqref{prelim:annular}. More explicitly, for
each $L>1$ there is a constant $C_L$ such that
\begin{equation}\label{high:scale-comparison}
 D(rs)\leq C_L D(r) \qquad (1\leq s\leq L)
\end{equation}
for all sufficiently small $r$. Indeed, applying
\eqref{prelim:annular} to $\{1\leq\rho\leq L\}$ gives
\[
 D(rs)=s^\alpha r^\alpha\max_{\rho(\xi)=s}u(\delta_r\xi)
 \leq L^\alpha C r^\alpha m(r)\leq C_L D(r).
\]
If $\limsup_{r\downarrow0}D(r)>0$, choose
\[
 0<d<\min\left\{\varepsilon_*,\limsup_{r\downarrow0}D(r)\right\},
\]
where $\varepsilon_*$ is given by Lemma~\ref{high:smallness}.
For large $j$ let $R_j$ be the first radius above $r_j$ at which
$D$ reaches $d$. The cited argument gives
\begin{equation}\label{high:first-crossing}
 R_j\to0,\qquad r_j/R_j\to0, \qquad D(R_j)=d,\qquad D(r)\leq d\quad(r_j\leq r\leq R_j).
\end{equation}
In fact $D$ exceeds $d$ at arbitrarily small fixed radii, giving
$R_j\to0$. A bounded subsequence of $R_j/r_j$ would contradict
\eqref{high:scale-comparison} and $D(r_j)\to0$.

Consider the rescaled solutions
\[
 U_j(\xi)=R_j^\alpha u(\delta_{R_j}\xi).
\]
The domains $B_{1/R_j}\setminus\{0\}$ exhaust the punctured group.
Since $\alpha p=\alpha+2$, we have
\[
 -\Delta_H U_j=U_j^p,\qquad
 \max_{\Sigma} U_j=d,\qquad
 U_j(\xi)\leq C_0\rho(\xi)^{-\alpha}
 \quad\bigl(0<\rho(\xi)<1/(2R_j)\bigr).
\]
To see that the limit is positive, let $K$ be a fixed compact
annulus in $\HH\setminus\{0\}$. By \eqref{prelim:annular} on
$K\cup\Sigma$, there are constants $c_K,C_K>0$ such that
\[
 \inf_K U_j\geq c_K R_j^\alpha m(R_j),\qquad
 d=\max_{\Sigma}U_j\leq C_K R_j^\alpha m(R_j)
\]
for all sufficiently large $j$. Hence $\inf_KU_j\geq c_Kd/C_K>0$.
Applying Lemma~\ref{prelim:compactness} on successive annuli
$\{1/k<\rho<k\}$, $k\geq2$, and taking a diagonal subsequence,
we obtain
\[
 U_j\longrightarrow U
 \quad\text{in }C^\infty_{\mathrm{loc}}(\HH\setminus\{0\}).
\]
The limit satisfies
\[
 U>0,\qquad -\Delta_HU=U^p\quad\text{in }\HH\setminus\{0\},
 \qquad \max_\Sigma U=d.
\]
By the scale separation in \eqref{high:first-crossing}, for each
fixed $s\in(0,1)$ we eventually have $r_j<R_js<R_j$, so
\[
 \max_{\rho=s}s^\alpha U_j=D(R_js)\leq d.
\]
Letting $j\to\infty$ gives
\[
 U(\xi)\leq d\,\rho(\xi)^{-\alpha}\qquad(0<\rho(\xi)<1).
\]
Lemma~\ref{high:smallness} now extends $U$ across zero.
Since $\max_\Sigma U=d>0$, this contradicts the
Liouville theorem of Ma and Ou \cite[Theorem~1.1]{MaOu2023}.

It follows that $D(r)\to0$. In particular, there exists $r_0>0$
such that $D(r)\leq\varepsilon_*$ for every $0<r<r_0$. Thus
\[
 u(\xi)\leq\varepsilon_*\rho(\xi)^{-\alpha}
 \qquad (0<\rho(\xi)<r_0).
\]
Applying Lemma~\ref{high:smallness} to $u$ itself gives removability.
Conversely, if the singularity is removable, boundedness near zero
and $\alpha>0$ imply $\rho^\alpha u\to0$.
For a nonremovable singularity we thus have
$\liminf_{\xi\to0}\rho(\xi)^\alpha u(\xi)>0$.
Combining this with \eqref{high:MO-upper} and adjusting constants
on a compact annulus proves \eqref{eq:subcritical-twosided}.
\end{proof}

\paragraph{Acknowledgements} The research of M.~Xu is supported by the China Postdoctoral Science Foundation (No.~2026M800552). The research of H.~Yang is supported by NSFC (No. 12671139 and No. 12301140). The authors used AI-assisted tools, principally ChatGPT/Codex, for brainstorming and manuscript editing. AI output was not treated as a mathematical authority. The authors independently worked and verified all theorem statements, proofs, calculations, constants, citations, and final prose, and take full responsibility for the contents of the paper.

\newpage

\noindent M.~Xu

\noindent School of Mathematical Sciences\\
Fudan University, Shanghai 200433, China \\
Email: \href{mailto:meiqing_xu@fudan.edu.cn}{\nolinkurl{meiqing_xu@fudan.edu.cn}}

\bigskip

\noindent H.~Yang

\noindent School of Mathematical Sciences\\
Shanghai Jiao Tong University, Shanghai 200240, China \\
Email: \href{mailto:hui-yang@sjtu.edu.cn}{\nolinkurl{hui-yang@sjtu.edu.cn}}

\end{document}